%% file: main.tex
\documentclass[12pt]{article}
\usepackage[T1]{fontenc}
\usepackage[utf8]{inputenc}
\usepackage[english]{babel}
\usepackage{lmodern}
\usepackage[letterpaper,left=0.95in,right=0.95in,top=1in,bottom=1.4in]{geometry}
\usepackage{amsmath,amssymb,amsthm,mathtools,bm}
\usepackage{graphicx,float}
\usepackage{xcolor,caption,subcaption}
\usepackage{microtype}
\usepackage{enumitem}
\usepackage[colorlinks=true,allcolors=blue,breaklinks=true]{hyperref}
\hypersetup{pdftitle={General Solution and Numerical Optimization for Shortest Average Expected Paths in Bellman's Lost-in-a-forest Problem},pdfauthor={Zhipeng Deng},pdfsubject={Expected first-exit length, boundary contacts, survival geometry and refined numerical optimization}}
\newtheorem{theorem}{Theorem}[section]
\newtheorem{proposition}[theorem]{Proposition}

\newtheorem{corollary}[theorem]{Corollary}
\theoremstyle{definition}
\newtheorem{definition}[theorem]{Definition}
\theoremstyle{remark}

\input{data/numerical_values.tex}

\definecolor{keywordcolor}{rgb}{0.7,0.1,0.1}
\definecolor{commentcolor}{rgb}{0.4,0.4,0.4}
\definecolor{symbolcolor}{rgb}{0.0,0.1,0.6}
\definecolor{sortcolor}{rgb}{0.1,0.5,0.1}

\usepackage{listings}
\lstdefinelanguage{lean}{morekeywords={import,open,namespace,end,theorem,lemma,def,abbrev,structure,variable,by,exact,apply,have,let,if,then,else,fun,where,noncomputable},sensitive=true,morecomment=[l]{--},morestring=[b]"}

\lstdefinestyle{LeanCode}{
  language=lean,
  basicstyle=\ttfamily\fontsize{8pt}{8pt}\selectfont,
  keywordstyle=[1]{\color{keywordcolor}},
  keywordstyle=[2]{\color{sortcolor}},
  commentstyle=\itshape\color{commentcolor},
  stringstyle=\ttfamily,
  breaklines=true,
  breakatwhitespace=false,
  columns=fullflexible,
  keepspaces=true,
  showstringspaces=false,
  tabsize=2,
  extendedchars=false,
  captionpos=b
}

\title{General Solution and Numerical Optimization for Shortest Expected Paths in Bellman's Lost-in-a-forest Problem}
\author{Zhipeng Deng}
\date{}

\begin{document}
\maketitle

\begin{abstract}
Bellman's lost-in-a-forest problem has two distinct performance criteria historically: the worst case escape and the expected mean length traveled before escape under specified probability law. In this paper, we extend the developed general solution and translation rotation boundary framework to the second criterion while preserving the boundary intersection constraints. For finitely many scenarios, the objective is a weighted first arrival sum, equivalently a sum of segment lengths charged by the probability mass still awaiting escape. We prove its exact correspondence with boundary contact optimization over all visit orders. A survival-probability representation yields explicit prefix support formulas for strips and triangles, with analytic integration over starting positions and segment progress. For general closed forest boundaries, we establish bounded-horizon existence and discretization convergence, and provide lower and upper certificates that distinguish feasible path evaluation from global optimality. Numerical calculations cover various configurations: line, circle, point target, paired lines, unit strip, and isosceles triangles. The comparisons illustrate the trade-off between early escape and complete path length. 
\end{abstract}



\tableofcontents

\input{sections/introduction.tex}
\input{sections/method.tex}

\section{Numerical results}
\label{sec:numerical}
\input{sections/results.tex}
\section{Discussion}
\label{sec:discussion}
\input{sections/discussion.tex}

\section{Conclusion}
\label{sec:conclusion}
\input{sections/conclusion.tex}

\addcontentsline{toc}{section}{References}
\bibliographystyle{plain}
\bibliography{references}
\section*{Formalized proofs in Lean}
The appendix provides formalized proof of this paper in Lean 4.
\lstinputlisting[style=LeanCode]{Bellman_Average_All.lean}

\textbf{AI usage disclosure:} The author provided the methodological framework, while GPT-6 Astra handled numerical calculations, assisted formalized proof in Lean, and polished the language. 

\medskip
\noindent College of Engineering and Computer Science, University of Central Florida, Orlando, FL, USA

\noindent Email: \href{mailto:zhipeng.deng@ucf.edu}{zhipeng.deng@ucf.edu}
\end{document}

%% file: data/numerical_values.tex
\newcommand{\JLine}{3.5492596692}
\newcommand{\LLine}{6.88826767}
\newcommand{\JCircleEntry}{1.9215363376}
\newcommand{\LCircleEntry}{3.53761531}
\newcommand{\JCircleExit}{0.6850739567}
\newcommand{\LCircleExit}{1.36373596}
\newcommand{\JPoint}{4.1415926536}
\newcommand{\LPoint}{7.28318531}
\newcommand{\JPerpendicular}{1.1567362946}
\newcommand{\LPerpendicular}{2.67371847}
\newcommand{\JMidpoint}{0.8969922522}
\newcommand{\LMidpoint}{1.82545770}
\newcommand{\JWedgeThirty}{1.5408068475}

\newcommand{\JWedgeSixty}{1.3321699028}

\newcommand{\JWedgeOneTwenty}{1.0245666751}

\newcommand{\JWedgeOneFifty}{0.9331959761}

\newcommand{\JStrip}{0.8817680514}
\newcommand{\LStrip}{2.61502871}
\newcommand{\JTriangleFifteen}{0.0792452185}
\newcommand{\LTriangleFifteen}{0.37881384}

\newcommand{\LTriangleSixty}{0.99674029}

\newcommand{\JTriangleEighty}{0.4834555213}
\newcommand{\LTriangleEighty}{2.32234578}
\newcommand{\LineMeanReduction}{4.43}
\newcommand{\LineLengthIncrease}{7.68}
\newcommand{\TriangleMeanReduction}{0.514}
\newcommand{\TriangleLengthIncrease}{1.50}

%% file: sections/introduction.tex
\section{Introduction}
\label{sec:introduction}

\subsection{Background and meaning of optimal escape path}

Bellman's lost-in-a-forest problem asks how a traveller should reach the boundary of a region when its shape and dimensions are known but the traveller's location and orientation are not. Gross's RAND research memorandum in 1955 records the problem and calls its deliberately incomplete verbal statement ``meaningless'', motivating precise choices of information and performance criterion \cite[p.~1]{Gross1955}. Bellman published this research problem in the \emph{Bulletin of the American Mathematical Society} in 1956 \cite{Bellman1956}. The mathematical formulation must specify the admissible paths, the uncertainty about the forest, the interpretation of escape, and the objective.

\begin{figure}[H]
\centering
\includegraphics[width=0.95\textwidth]{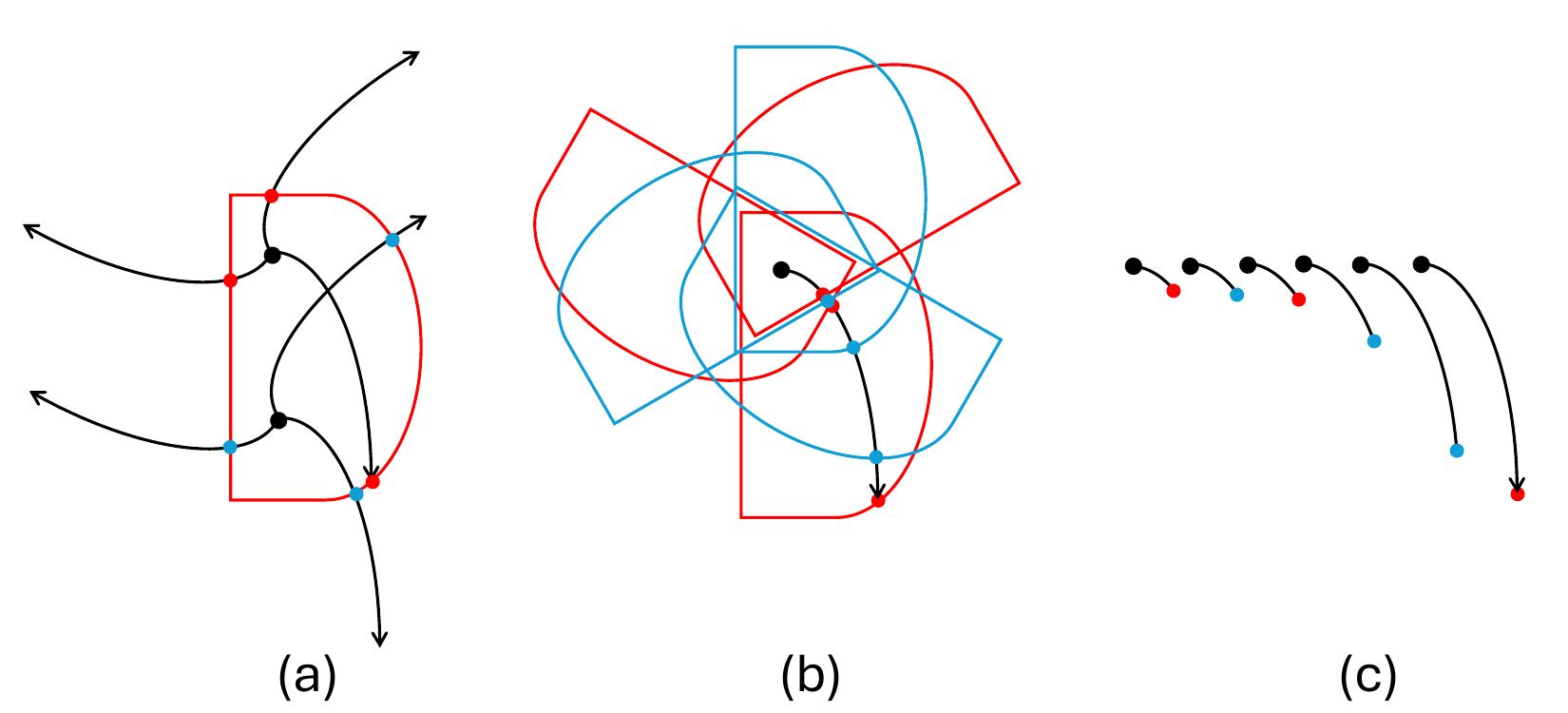}
\caption{Proof of concept and schematic distinction for a forest with irregular boundary. (a) The color outline is the forest. The black dot is the common path origin, black curves are escape path, and color dots are their first boundary contacts. (b) Change in perspective with rotated and translated forest boundary copies from fixed starting point. (c) Path before the first boundary contacts. In expected criteria, they were all used to calculate the expected length with weights, but the minimax criteria only consider the worst longest path.}\label{fig:objectives}
\end{figure}

Let $\gamma$ be a prescribed unit speed path and let $\tau_\gamma(\omega)$ denote its first escape time in a possible placement $\omega$ of the forest. The minimax and expected mean criteria are, respectively,
\begin{equation}
 \inf_{\gamma\in\Gamma}\sup_{\omega\in\Omega}\tau_\gamma(\omega)
 \qquad\text{and}\qquad
 \inf_{\gamma\in\Gamma}\int_\Omega\tau_\gamma(\omega)\,\mathrm d\mu(\omega),
 \label{eq:introduction-criteria}
\end{equation}
where $\Gamma$ is the admissible class and $\mu$ is a specified probability law. The first controls the latest escape; the second rewards early escape over the distribution of placements. In either case, the traveller follows a single prescribed path until the boundary is first reached. At constant speed, expected time and expected travelled length differ only by the speed factor. Figure~\ref{fig:objectives} illustrates the two criteria for a forest with a complex boundary.

As another variation of lost-in-a-forest problem, the expected version requires a probability model. For a bounded forest with both position and orientation unknown, this paper uses a uniform interior starting point and an independent uniform orientation. 

\subsection{Literature review}

For minimax search objective, Isbell determined the search pattern for a straight shoreline at a known distance \cite{Isbell1957}. Gluss studied minimax search for a circle \cite{GlussCircle1961}. Finch and Wetzel surveyed escape paths and their relation to universal curve covering \cite{FinchWetzel2004}. Movshovich and Wetzel established uniqueness results for escape paths in a family of near equilateral isosceles triangles \cite{MovshovichWetzel2011}. Croft, Falconer, and Guy describe the broader geometric context \cite{CroftFalconerGuy1991}. Deng formulated escape through contacts with translated and rotated forest boundaries \cite{DengGeneral2025}. Related papers examine the framework's justification \cite{DengProof2026}, the infinite strip \cite{DengStrip2026}, triangular forests \cite{DengTriangles2026}, and higher dimensional escape--covering relations \cite{DengDuality2026}.

For expected length search objective, Gluss approximated least expected distance search for a shoreline with known distance and unknown direction \cite{Gluss1961}. Finch and Shonder optimized restricted average escape strategies for the unit strip and investigated straight paths in the disk \cite{FinchShonder2016}. Finch and Zhu derived minimax and mean parameters within a logarithmic spiral shoreline search model \cite{FinchZhu2016}. Treeby and Wang proved that straight paths minimize expected escape time from Euclidean balls with uniform starting points in every dimension \cite{TreebyWang2026}. Mean directional distances also arise in geometric probability studies by Coleman \cite{Coleman1969} and Hopkins et al.\ \cite{HopkinsEtAl2024}. Conley and Georgiou developed spatial discretization and nonlinear optimization for average disk inspection, including trade-offs with worst case cost \cite{ConleyGeorgiou2025}. Georgiou studied the equivalent known distance shoreline problem through geometric optics formulation \cite{Georgiou2026,Georgiou2025Full}. However, Fermat's principle in optics is not general method, and it cannot guarantee globally optimal. Blum et al. expressed minimum latency using segment costs weighted by the number of requests still awaiting service \cite{BlumEtAl1994}. K\"ubel and Langetepe considered competitive escape when the forest's shape is unknown \cite{KuebelLangetepe2021}. These results depend on the available information, the probability law, and the admissible path class. A uniform starting point in a disk differs from a start conditioned on a fixed distance from its centre, and competitive search with an unknown forest differs from expectation over placements of a known forest. Finch and Wetzel’s survey paper also noted the lack of results and the insufficient attention paid to average escape path \cite{FinchWetzel2004}. Existing expected formulations and exact special case solutions motivate a general computational treatment across forest geometries.

\subsection{Purpose and contributions}

This paper extends our boundary contact general framework of Bellman's forest problem to expected first exit length while preserving its geometric feasibility constraints. Segment costs are weighted by the number of scenarios still awaiting escape, or by their remaining probability for a nonuniform prior. We develop both a contact formulation and a survival probability representation, derive exact integrations over starting positions for strips and triangles, and prove general convergence results under explicit assumptions. The certification results apply to nonconvex and disconnected forests as well as convex ones; bounded forests also admit a constructive completion bound and a quantified terminal horizon correction. The numerical examples follow the prescribed start cases of the general framework.

The structure of this paper is as follows:
Section~\ref{sec:method} gives the formulation and proofs, Section~\ref{sec:numerical} presents the numerical results, Section~\ref{sec:discussion} examines their geometry and extensions, and Section~\ref{sec:conclusion} concludes the paper.

%% file: sections/method.tex
\section{General solution and proof}
\label{sec:method}

\subsection{Forest scenarios and two optimization criteria}

The general solution extends the developed translation-rotation boundary framework for Bellman's forest problem \cite{DengGeneral2025}, and the definition and proof approach are similar to previous studies \cite{DengProof2026}. Let $B\subset\mathbb R^d$, $d\geq1$, be a closed target set. In an escape problem,
$B=\partial K$ is the boundary of a closed forest $K$ and the starting point
belongs to $K$. Allowing a general closed target also includes finding a line,
entering a circle from outside, and searching for a point. A scenario
$\omega=(x,R)$ consists of a starting point $x$ and an orientation
$R\in SO(d)$. In the searcher's coordinates the target is
\begin{equation}
 B_\omega=R^{-1}(B-x).
 \label{eq:mean-motion}
\end{equation}
Indeed, $x+R\gamma(s)\in B$ if and only if $\gamma(s)\in B_\omega$.
This is the motion reversal principle of
\cite{DengGeneral2025,DengProof2026}; its closed-set formulation and extension
to group actions are given in \cite[Proposition~2.7]{DengDuality2026}.
Only the objective changes in the present work.

The admissible scenario space $\Omega$, with its relative topology, is
supplied with a Borel probability measure $\mu$. We assume measurability of the first-hit functions below; continuous
rigid motions of a closed target satisfy this requirement. This additional datum is essential: a worst-case problem does not
determine an expected problem until the distribution of the unknown state is
specified. For a continuous trace $\eta:[0,1]\to\mathbb R^d$, its Euclidean length is
\[L(\eta)=\sup_{0=t_0<\cdots<t_m=1}\sum_{j=1}^m\|\eta(t_j)-\eta(t_{j-1})\|.\]
A path is a rooted, rectifiable continuous curve, parametrized by arclength and traversed at unit
speed until its terminal point; self-intersections are allowed. Write
$\gamma:[0,L(\gamma)]\to\mathbb R^d$, where $L(\gamma)$ is its complete
prescribed length, $\gamma(0)=0$, and
\begin{equation}
 \tau_\gamma(\omega)
 =\inf\{s\in[0,L(\gamma)]:\gamma(s)\in B_\omega\},
 \qquad \inf\varnothing=+\infty.
 \label{eq:mean-firsthit}
\end{equation}
Boundary contact is counted as success, including tangential contact.
Thus $\tau_\gamma$ is the length actually traveled before the first
successful observation, not the length of an assigned later contact.

\begin{definition}[Universal escape and mean escape length]
Let $\mathcal A$ consist of finite-length paths that meet $B_\omega$ for
every $\omega\in\Omega$. The minimax and expected problems are, respectively,
\begin{align}
 T_*&=\inf_{\gamma\in\mathcal A}T(\gamma),
 &T(\gamma)&=\operatorname*{minimize}\sup_{\omega\in\Omega}\tau_\gamma(\omega),
 \label{eq:mean-minimax}\\
 J_*&=\inf_{\gamma\in\mathcal A}J(\gamma),
 &J(\gamma)&=\operatorname*{minimize}\int_\Omega\tau_\gamma(\omega)\,d\mu(\omega).
 \label{eq:mean-objective}
\end{align}
An irrelevant terminal part after all scenarios have succeeded may be removed,
so an optimal path may be taken to have length $T(\gamma)$. For a delivered
candidate with a terminal geometric guard, we retain the distinction
$T(\gamma)\leq L(\gamma)$.
\end{definition}

The supremum in \eqref{eq:mean-minimax} is a genuine supremum, rather than
an essential supremum: universal feasibility has scenarios of zero
probability. The same boundary intersection requirements define
$\mathcal A$ in both problems. In \eqref{eq:mean-objective}, one deterministic
path is optimized and the expectation is taken over forest scenarios.
At constant speed $v>0$, the expected time is $J(\gamma)/v$.

In the numerical experiments, orientation is uniform on $[0,2\pi)$.
For a known starting point this is the only random variable. For a region,
the starting position is independently uniform with respect to area. For
the infinite unit strip, the transverse offset is uniform on $[0,1]$,
independently of orientation; longitudinal translation has no effect. 

As for the calculation for forest with complex boundary, for a polygonal representation of any bounded forest, including a nonconvex
forest, choose starting positions and rotations $\omega_i=(x_i,R_i)$ and
probability weights $w_i$. For each trial path, intersect its segments with the
entire transformed boundary $R_i^{-1}(\partial K-x_i)$ in traversal order and
retain the first contact. An exit followed by a re-entry on the same segment
must still be counted at that first contact. With these first hit lengths
$\tau_i$, the two sampled optimizations are
\begin{equation}
 \operatorname*{minimize}_{\gamma,t} t
 \quad\text{subject to }\tau_i\leq t\ (i=1,\ldots,N),
 \qquad\text{and}\qquad
 \operatorname*{minimize}_{\gamma}\sum_{i=1}^N w_i\tau_i,
 \label{eq:complex-two-programs}
\end{equation}
with the same admissible paths and escape requirements. The first minimizes
the latest escape; the second minimizes the probability-weighted travelled
length. Neither is obtained by independently choosing the nearest boundary
point for each scenario: one prescribed path must serve all scenarios.
The boundary representation, path resolution, and scenario quadrature are
refined, and first contacts are independently reevaluated. An arbitrary
bounded forest admits a universal completion by appending a straight segment
of length $\operatorname{diam}(K)$; its first hit contribution must be included
in either objective.

Figure~\ref{fig:objectives} illustrates the objective distinction using a
complex boundary and a finite set of scenarios.

\subsection{Weighted boundary contact formulation}

Similar to the discrete method used previously with traveling salesperson problem with neighborhoods \cite{DengGeneral2025} and discussed weighted path \cite{DengDuality2026}, we choose scenarios $\omega_0,\ldots,\omega_{N-1}$ with probabilities
$w_i>0$, $\sum_iw_i=1$. Let $a=(a_0,\ldots,a_{N-1})$ be a permutation,
select $p_i\in B_{\omega_i}$, and put
\[
 p_{a_{-1}}=0,\qquad
 \ell_i=\|p_{a_i}-p_{a_{i-1}}\|,\qquad
 t_k=\sum_{i=0}^k\ell_i.
\]
The probability-weighted scheduled arrival cost is
\begin{equation}
 A_N(a,p)=\sum_{k=0}^{N-1}w_{a_k}t_k
 =\sum_{i=0}^{N-1}\left(\sum_{k=i}^{N-1}w_{a_k}\right)\ell_i.
 \label{eq:mean-weighted}
\end{equation}
For equally likely scenarios the objective function becomes exactly
\begin{equation}
 A_N(a,p)=\frac1N\left[
 N\|p_{a_0}\|+
 \sum_{i=1}^{N-1}(N-i)\|p_{a_i}-p_{a_{i-1}}\|
 \right].
 \label{eq:mean-equalweights}
\end{equation}
The factor $1/N$ does not affect a minimizer at a fixed resolution, but it
is required to interpret the value as a mean and to pass to a continuum
limit. With $M$ starting positions and $N$ orientations, $MN$ replaces $N$
when all resulting scenarios are equally weighted. The boundary constraints
$p_i\in B_{\omega_i}$ are unchanged.

\begin{theorem}[Exact finite latency formulation]
\label{thm:mean-finite}
For a finite family of nonempty closed targets, the minimum first-arrival
mean over all finite paths meeting every target equals
\begin{equation}
 \operatorname*{minimize}_{a\in\mathfrak S_N,\ p_i\in B_{\omega_i}} A_N(a,p).
 \label{eq:mean-finiteproblem}
\end{equation}
The minimum is attained. The equivalence also holds when both problems
are restricted to paths of total length at most a given $H$; restricted
attainment is asserted when that feasible class is nonempty.
\end{theorem}
\begin{proof}
The polygonal path associated with $(a,p)$ meets every target, possibly
before its scheduled contact. Consequently its actual mean is at most
$A_N(a,p)$. Conversely, take any feasible path, record its first contact
with each target, and order those contacts by their occurrence times.
Replace the intervening subarcs by their chords. Each selected point
remains on its target and every scheduled cumulative length is no larger
than the corresponding original first arrival length. Thus the scheduled
cost of this polygon is no larger than the original mean. Taking infima
in both directions proves equality. Ties give repeated vertices and cause
no difficulty. If $w_{\min}=\min_iw_i$, then
$A_N\geq w_{\min}\sum_i\ell_i$. An objective bounded sequence therefore
has all selected points in a common compact ball. Closedness of the
targets and finiteness of the permutation set give attainment. Chord
replacement also preserves a prescribed upper length bound.
\end{proof}

The proof is the latency analogue of the polygonal reduction in
\cite[Theorem~5]{DengProof2026} and
\cite[Theorem~2.8]{DengDuality2026}. Its global equivalence does not imply
that an arbitrary fixed-order local solution has the stated scheduled
arrival times. For every candidate polygon $P$,
\begin{equation}
 \sum_iw_i\tau_P(\omega_i)\leq A_N(a,p),
 \label{eq:mean-overcount}
\end{equation}
with equality when the assigned visits agree with actual first contacts.
The computations therefore evaluate first intersections along complete
segments and update contact order when appropriate. Testing only the
vertices can miss a circle entry followed by an exit on the same segment.

\subsection{Survival probabilities and prefix geometry}

For $s\geq0$, define the surviving probability
$S_\gamma(s)=\mu\{\omega:\tau_\gamma(\omega)>s\}$. Tonelli's theorem gives
the fundamental identity
\begin{equation}
 J(\gamma)=\int_0^\infty S_\gamma(s)\,ds.
 \label{eq:mean-survival}
\end{equation}
Indeed, $\tau_\gamma(\omega)=\int_0^\infty
\mathbf 1_{\{s<\tau_\gamma(\omega)\}}\,ds$.
The identity is valid even when either side is infinite. For a complete
path, the upper integration limit can be replaced by either $T(\gamma)$
or $L(\gamma)$, because survival is zero afterwards.
Equation~\eqref{eq:mean-weighted} is its scheduled contact counterpart:
each segment is charged by the probability mass still awaiting its
assigned contact.

For arbitrary forest shapes, for escape from a closed forest $K$ with starting points in $K$, write
$P_s=\gamma([0,s])$ for the full path
prefix, extending a finite path constantly after its terminal point
when $s>L(\gamma)$.  This extension leaves every first-hit time unchanged,
including the value $+\infty$ for an unsuccessful scenario.
With the starting point and orientation distributed according
to the specified joint probability law $\mu$, the exact surviving
scenario set is
\begin{equation}
 \begin{aligned}
 \mathcal V_s&=\{(x,R)\in\Omega:x+RP_s\subset\operatorname{int}K\},\\
 S_\gamma(s)&=\mu(\mathcal V_s),\qquad
 J(\gamma)=\int_0^\infty\mu(\mathcal V_s)\,ds.
 \end{aligned}
 \label{eq:mean-general-surviving-set}
\end{equation}
Indeed, a continuous path starting in $K$ has not met $\partial K$
by time $s$ precisely when its entire prefix lies in the interior.
An initial boundary point has first hit time zero.  Conditional on a
fixed orientation, the surviving starting positions are therefore
$\bigcap_{0\leq t\leq s}(\operatorname{int}K-R\gamma(t))$.
These statements allow nonconvex and disconnected forests, holes, and
nonsmooth boundaries, and do not require a uniform starting distribution.
The full trace $P_s$ must be retained for a nonconvex forest; replacing
it by its convex hull is a separate simplification requiring convexity.

Suppose now that $K$ is a convex body and the starting point is uniform
in $K$, independently of orientation. Put
$C_s=\operatorname{conv}\gamma([0,s])$. Conditional on an
orientation $R$, the surviving starting positions have the same volume as
\begin{equation}
 E_s(R)=\bigcap_{0\leq u\leq s}(K-R\gamma(u))
       =K\ominus RC_s,
 \qquad
 S_\gamma(s\mid R)=\frac{|E_s(R)|}{|K|}.
 \label{eq:mean-erosion}
\end{equation}
Here $K\ominus A=\{x:x+A\subseteq K\}$ and $|\cdot|$ denotes volume.
Strict survival requires containment in the interior of $K$. Passing to
the closed intersection in \eqref{eq:mean-erosion} changes only a set of
volume zero: when this convex intersection has positive volume its
boundary has zero volume, and otherwise its entire volume is zero.
The starting point is included in the prefix, so $E_s(R)\subseteq K$.
For nonconvex forests the exact surviving set is still the intersection
of the interior translates. Its volume equality with the closed
intersection requires additional regularity, and replacing the trace by
its convex hull need not be valid.

Write $h_s(u)=\max_{0\leq t\leq s}u\cdot\gamma(t)$ and
$u_\theta=(\cos\theta,\sin\theta)$, and put $[r]_+=\max\{r,0\}$.
For the unit strip, a fixed
orientation leaves an interval of admissible offsets of length
$[1-h_s(u_\theta)-h_s(-u_\theta)]_+$. Hence
\begin{align}
 J_{\rm strip}(\gamma)
 &=\frac1\pi\int_0^\pi\int_0^{T(\gamma)}
   [1-h_s(u_\theta)-h_s(-u_\theta)]_+\,ds\,d\theta,
 \label{eq:mean-strip}\\
 &h_T(u_\theta)+h_T(-u_\theta)\geq1
 \quad\hbox{for every }\theta.
 \label{eq:mean-stripfeasible}
\end{align}
The terminal constraint is the same width condition used in
\cite{DengStrip2026}.

There is a similar closed expression for a simplex. Let its unit outward
normals be $n_j$, facet offsets $b_j$, and opposite altitudes $H_j$,
$j=0,\ldots,d$. The barycentric coordinates of $x\in K$ are
$\lambda_j(x)=(b_j-n_j\cdot x)/H_j$, with $\sum_j\lambda_j=1$.
After a prefix, survival requires
$\lambda_j(x)>h_s(R^{-1}n_j)/H_j$ for every $j$. Subtracting these lower
bounds leaves a simplex whose linear scale is $1-G_s(R)$, where
\begin{equation}
 G_s(R)=\sum_{j=0}^d\frac{h_s(R^{-1}n_j)}{H_j}.
 \quad\text{Consequently}\quad
 S_\gamma(s\mid R)=[1-G_s(R)]_+^d.
 \label{eq:mean-simplex}
\end{equation}
Universal boundary contact by time $T$ is equivalent to $G_T(R)\geq1$
for every orientation. If the inequality fails, strictly positive residual
barycentric coordinates exhibit a starting point for which the complete
path remains in the interior.

For the unit-base isosceles triangle
\[
 K_\alpha=\operatorname{conv}
 \{(0,0),(1,0),(\frac12,\frac12\tan\alpha)\},
 \qquad 0<\alpha<\frac\pi2,
\]
$\alpha$ is either equal \emph{base angle}, not the apex angle. A rotation
of the normal convention used in \cite{DengTriangles2026} gives
\begin{align}
 G_s(\theta;\alpha)
 &=\frac{h_s(u_{\theta+\pi+\alpha})+
          h_s(u_{\theta+\pi-\alpha})+
          2\cos\alpha\,h_s(u_\theta)}{\sin\alpha},
 \label{eq:mean-triG}\\
 J_\alpha(\gamma)
 &=\frac1{2\pi}\int_0^{2\pi}\int_0^{T(\gamma)}
      [1-G_s(\theta;\alpha)]_+^2\,ds\,d\theta,
 \label{eq:mean-triangle}\\
 G_T(\theta;\alpha)&\geq1
 \quad\hbox{for every }\theta.
 \label{eq:mean-trianglefeasible}
\end{align}
Equations~\eqref{eq:mean-strip} and \eqref{eq:mean-triangle} integrate out
the starting position exactly. On a polygonal segment, each support is
the maximum of a previously attained constant and an affine function of
segment progress. After splitting at support switches, the strip
integrand is piecewise linear and the triangle integrand is piecewise
quadratic up to completion. Their time integrals are therefore analytic;
only orientation and the path representation need numerical discretization.

Specially for unit-base arbitrary triangles, the same calculation applies when the two base angles are different, as in
the triangle parametrization of \cite{DengTriangles2026}. Let
$\alpha>0$, $\beta>0$, and $\alpha+\beta<\pi$, and define
\begin{equation}
 \begin{gathered}
 H_{\alpha,\beta}=\frac{\sin\alpha\sin\beta}{\sin(\alpha+\beta)},
 \\
 K_{\alpha,\beta}=\operatorname{conv}
 \left\{(0,0),(1,0),
 \left(\frac{\sin\beta\cos\alpha}{\sin(\alpha+\beta)},
 H_{\alpha,\beta}\right)\right\}.
 \end{gathered}
 \label{eq:mean-arbitrary-triangle-geometry}
\end{equation}
Here $\alpha$ is the angle at $(0,0)$, $\beta$ is the angle at $(1,0)$,
and $|K_{\alpha,\beta}|=H_{\alpha,\beta}/2$. The start is uniform in this
triangle, independently of a uniform orientation. In the rotated normal
convention of \eqref{eq:mean-triG}, the outward normals have angles
$0$, $\pi+\alpha$, and $\pi-\beta$. Their opposite altitudes are,
respectively, $H_{\alpha,\beta}$, $\sin\alpha$, and $\sin\beta$.
Here $\theta$ is the direction of the rotated base outward normal in path
coordinates. A physical rotation $R_\psi$ of the prefix in the displayed
horizontal-base triangle therefore corresponds to
$\theta=-\pi/2-\psi$ modulo $2\pi$. For a completed candidate
$\gamma$ of length $L(\gamma)$, \eqref{eq:mean-simplex} gives
\begin{align}
 G_s(\theta;\alpha,\beta)
 &=\frac{h_s(u_{\theta+\pi+\alpha})}{\sin\alpha}
   +\frac{h_s(u_{\theta+\pi-\beta})}{\sin\beta}\notag\\
 &\quad+\frac{\sin(\alpha+\beta)}{\sin\alpha\sin\beta}\,
      h_s(u_\theta),
 \label{eq:mean-arbitrary-triangle-G}\\
 S_\gamma(s\mid\theta)
 &=[1-G_s(\theta;\alpha,\beta)]_+^2,
 \label{eq:mean-arbitrary-triangle-survival}\\
 J_{\alpha,\beta}(\gamma)
 &=\frac1{2\pi}\int_0^{2\pi}\int_0^{L(\gamma)}
      [1-G_s(\theta;\alpha,\beta)]_+^2\,ds\,d\theta,
 \label{eq:mean-arbitrary-triangle-J}\\
 G_{L(\gamma)}(\theta;\alpha,\beta)&\geq1
 \quad\hbox{for every }\theta.
 \label{eq:mean-arbitrary-triangle-feasible}
\end{align}
Indeed, intersecting the three inward shifted side half planes subtracts
the three support-to-altitude ratios from the available sum of barycentric
coordinates. The surviving triangle has linear scale $1-G_s$ when that
quantity is positive; its area fraction is therefore its square. When
$G_s\geq1$, no starting point keeps the entire prefix strictly inside the
forest. This also proves the terminal condition in
\eqref{eq:mean-arbitrary-triangle-feasible}.
Multiplication of that condition by $\sin\alpha\sin\beta$ recovers the
triangle support constraint in \cite{DengTriangles2026}. The expected-length
objective additionally uses the surviving area along every path prefix.

For a polygonal candidate and angular nodes
$\theta_q=2\pi(q+\eta)/Q$, $q=0,\ldots,Q-1$, the numerical objective is
\begin{equation}
 \widehat J_{\alpha,\beta,Q}(\gamma)
 =\frac1Q\sum_{q=0}^{Q-1}\int_0^{L(\gamma)}
      [1-G_s(\theta_q;\alpha,\beta)]_+^2\,ds,
 \qquad 0\leq\eta<1.
 \label{eq:mean-arbitrary-triangle-discrete}
\end{equation}
The integral on each segment is evaluated after splitting at support
switches and at completion, exactly as for an isosceles triangle. Continuous
terminal feasibility is checked separately from the quadrature nodes.
The finite support-based completion check in
Section~\ref{sec:general-proof-certificate} applies with these three coefficients.
These formulas include acute, right, and obtuse nondegenerate triangles;
no ordering of the base angles is imposed. Setting $\beta=\alpha$ gives
$H_{\alpha,\alpha}=\tfrac12\tan\alpha$ and reduces
\eqref{eq:mean-arbitrary-triangle-G} to \eqref{eq:mean-triG}.

\subsection{Proof and certificate of general solution}
\label{sec:general-proof-certificate}

The general formulation uses the closed target family $B_\omega$, its
probability law, and first contact with the entire path.  The
motion-reversal identity, Theorem~\ref{thm:mean-finite}, and
\eqref{eq:mean-survival} thus apply independently of the forest's shape.
The arguments below complete this formulation by establishing existence,
discretization convergence under stated hypotheses, and two-sided
certification. 

For example, for any nonempty bounded closed forest one may take
$\Omega=K\times SO(d)$.  This space is compact, and the target graph
\[
 \{(x,R,z):x+Rz\in\partial K\}
\]
is closed by continuity of rigid motions and closedness of $\partial K$.
A straight path of length $\operatorname{diam}(K)$ is universally
feasible, as proved in Corollary~\ref{cor:mean-diameter-completion}.
These compactness and feasibility facts do not require a convex,
connected, or smooth forest.  The additional first-contact continuity
assumption of the ordinary sampled-scenario convergence theorem must
still be verified when that theorem is used. The following proof includes existence, discretization, and certificates.

\paragraph{Existence and discretization.}

We state the convergence claim with its compactness assumption explicitly.
An upper bound on a mean does not bound the length of a terminal part
serving a very small probability mass. 

Assume $\Omega$ is compact metrizable and the target graph
$\{(\omega,z):z\in B_\omega\}$ is closed. Fix a terminal horizon $H<\infty$.
Let $\mathcal A_H$ consist of $1$-Lipschitz paths on $[0,H]$, rooted at
zero, which meet every target by time $H$. In this setting a hitting time is
the first contact within $[0,H]$, with failure assigned $+\infty$. A completed unit-speed path
is extended constantly to $H$. Conversely, let $a(t)$ be the length of
a rooted $1$-Lipschitz path $\gamma$ on $[0,t]$. Its arclength
parametrization $\delta$ satisfies $\delta(a(t))=\gamma(t)$ and
$a(t)\leq t$, so every target is reached no later and the complete length
is $a(H)\leq H$. Thus this compact parametrization does not change the optimum among complete paths of length at most $H$.

\begin{proposition}[Existence at a bounded terminal horizon]
\label{prop:mean-existence}
If $\mathcal A_H\ne\varnothing$, the mean has a minimizer on
$\mathcal A_H$. Writing $J_{*,H}$ for this minimum,
$J_{*,H}\downarrow J_*$ as $H\to\infty$ through feasible horizons.
\end{proposition}
\begin{proof}
Rooted $1$-Lipschitz paths on $[0,H]$ form a compact set in the uniform
topology. Under uniform path convergence, each fixed closed-target
intersection persists by taking a convergent subsequence of hitting
times. Hence $\mathcal A_H$ is closed. The same argument proves
\[
 \tau_\gamma(\omega)\leq
 \liminf_n\tau_{\gamma_n}(\omega_n)
 \quad\hbox{if }\gamma_n\to\gamma\hbox{ uniformly and }\omega_n\to\omega.
\]
Fatou's lemma gives lower semicontinuity of $J$ and therefore attainment.
Finally, every finite complete path belongs to some $\mathcal A_H$ after
arclength parametrization and constant extension.
\end{proof}

\begin{theorem}[Convergence of the weighted scenario formulation]
\label{thm:mean-convergence}
Let finite scenario sets $\Omega_n$ have mesh tending to zero in $\Omega$,
and let their probability measures $\mu_n$ converge weakly to $\mu$.
Let $v_{n,H}$ be the exact finite optimum, subject to completion of every
sampled scenario by $H$. Suppose that, for every $\varepsilon>0$, there
exists $\gamma_\varepsilon\in\mathcal A_H$ such that
\[
 J(\gamma_\varepsilon)\leq J_{*,H}+\varepsilon
 \quad\text{and}\quad
 \omega\longmapsto\tau_{\gamma_\varepsilon}(\omega)
 \text{ is continuous at }\mu\text{-almost every }\omega.
\]
Then $v_{n,H}\to J_{*,H}$. Every uniformly convergent subsequence of
asymptotically optimal finite solutions has an optimal continuum limit.
Here asymptotic optimality means sampled feasibility and
$\int_\Omega\tau_{\gamma_n}\,d\mu_n\leq v_{n,H}+\varepsilon_n$
for some $\varepsilon_n\geq0$ with $\varepsilon_n\to0$.
\end{theorem}
\begin{proof}
Take a subsequence realizing the lower limit of $v_{n,H}$ and corresponding
minimizers. Compactness supplies a uniformly convergent further subsequence.
For any $\omega\in\Omega$, choose sampled $\omega_n\to\omega$; compactness
of hitting times and the closed target graph imply that the limit path
hits $B_\omega$ by $H$. It is therefore universally feasible. The joint
lower semicontinuity established above and the Portmanteau inequality for
$\delta_{\gamma_n}\otimes\mu_n$ yield
$J_{*,H}\leq J(\gamma)\leq\liminf_n v_{n,H}$.
For the reverse inequality, $\gamma_\varepsilon$ is feasible for every
finite problem. Its hitting time function is bounded by $H$ and is
$\mu$-almost everywhere continuous, so weak convergence gives
$\int\tau_{\gamma_\varepsilon}\,d\mu_n\to
J(\gamma_\varepsilon)$. Hence
$\limsup_n v_{n,H}\leq J_{*,H}+\varepsilon$. Let $\varepsilon\downarrow0$.
The same lower-limit argument treats every cluster point of
asymptotically optimal solutions.
\end{proof}

The theorem concerns exact global values of the discrete problems. Unlike nested
minimax values, weighted mean values need not be monotone under refinement.
First contact continuity requires attention at grazing or switching
configurations. A transverse first contact at a time strictly between
$0$ and $H$, with a continuously varying smooth boundary, supplies a
standard sufficient condition. Atomlessness of $\mu$
alone does not prove that all discontinuities have zero probability.
For a fixed path, bounded almost-everywhere continuous hitting times also
suffice for consistent quadrature, independently of the optimization claim.

\paragraph{A shape independent discretization for certification.}
There is also a convergent relaxation that does not require almost everywhere
continuity of a near optimal path's first hit function.  It enlarges targets
over scenario cells and is distinct from the sampled boundary optimization
used for the numerical candidates.

\begin{theorem}[Convergence of scenario-cell target relaxations]
\label{thm:mean-cell-relaxation}
Assume the compact scenario space and closed target graph specified above,
and fix $H$ with $\mathcal A_H\ne\varnothing$.  Let
$\{D_{n,i}\}_{i=1}^{m_n}$ be finite Borel partitions of $\Omega$ into
nonempty cells, each partition refining its predecessor, with
$\max_i\operatorname{diam}(D_{n,i})\to0$.  Define
\begin{equation}
 w_{n,i}=\mu(D_{n,i}),\qquad
 \widehat B_{n,i}=\bigcup_{\omega\in\overline{D_{n,i}}}B_\omega.
 \label{eq:mean-cell-targets}
\end{equation}
Let $\widehat v_{n,H}$ be the minimum weighted first-hit cost for these
targets among rooted $1$-Lipschitz paths on $[0,H]$ meeting every
$\widehat B_{n,i}$ by $H$.  Cells of zero probability retain their
feasibility constraints.  Then the minima are attained and
\begin{equation}
 \widehat v_{n,H}\uparrow J_{*,H}.
 \label{eq:mean-cell-limit}
\end{equation}
Every uniform cluster point of minimizing paths is a minimizer in
$\mathcal A_H$.  In particular,
\[
 J_* = \lim_{H\to\infty}\lim_{n\to\infty}\widehat v_{n,H},
\]
where $H$ tends through feasible horizons and the indicated order of
limits is retained.
\end{theorem}
\begin{proof}
Each $\widehat B_{n,i}$ is closed: for a convergent sequence of its
points, compactness of $\overline{D_{n,i}}$ supplies a convergent
subsequence of the associated scenarios, and the closed target graph
contains the limit pair.  The finite feasible path set is a nonempty
closed subset of the compact space of rooted $1$-Lipschitz paths on
$[0,H]$.  Lower semicontinuity of first hit times gives attainment,
also for zero weights.  The chord replacement argument of Theorem~\ref{thm:mean-finite} also
applies to nonnegative weights under the same horizon restriction.

A universally feasible path hits the enlarged target of a cell no
later than it hits any original target from that cell.  Consequently
$\widehat v_{n,H}\leq J_{*,H}$.  Under refinement, every child target
is contained in its parent target, so the feasible sets shrink and
the integrated relaxed arrival costs increase.  Thus
$\widehat v_{n,H}$ is nondecreasing.

Take a uniformly convergent subsequence of finite minimizers
$\gamma_n\to\gamma$.  For each $\omega\in\Omega$, let $i_n(\omega)$
be its cell index.  At the first hit of
$\widehat B_{n,i_n(\omega)}$, the path $\gamma_n$ meets some
$B_{\omega_n}$ with
$\omega_n\in\overline{D_{n,i_n(\omega)}}$ and $\omega_n\to\omega$.
Because $B_{\omega_n}\subseteq\widehat B_{n,i_n(\omega)}$, that event
is also the first hit of $B_{\omega_n}$: an earlier component hit
would already have hit the union.  The joint lower semicontinuity
of first-hit time therefore gives
\[
 \tau_\gamma(\omega)
 \leq\liminf_n
 \tau_{\gamma_n}(\widehat B_{n,i_n(\omega)})\leq H.
\]
Here $\tau_{\gamma_n}(\widehat B)$ denotes first contact with that
closed target.  In particular, $\gamma\in\mathcal A_H$, including
for scenarios in zero-mass cells.  The functions on the right are
constant on the measurable cells.  Fatou's lemma gives
\[
 J_{*,H}\leq J(\gamma)
 \leq\liminf_n\sum_i w_{n,i}\tau_{\gamma_n}(\widehat B_{n,i})
 =\lim_n\widehat v_{n,H}\leq J_{*,H}.
\]
All inequalities are equalities.  The final iterated limit follows
from Proposition~\ref{prop:mean-existence}.
\end{proof}

This theorem concerns exact global values of finite relaxed problems.
Constructing their enlarged targets and obtaining global lower bounds
may still be difficult.  In particular, $\widehat v_{n,H}$ bounds
$J_{*,H}$ from below, not necessarily $J_*$; the horizon cannot be
dropped from that conclusion.  Ordinary sampled boundary problems
keep the original constraints and require the separate regularity
conditions of Theorem~\ref{thm:mean-convergence}.  

\paragraph{Numerical evaluation and certificates.}

Three assertions must be distinguished: a path is universally feasible;
its mean is evaluated accurately; and its mean is globally minimal.
The first two give an upper construction for $J_*$. In particular, a sampled feasible
incumbent need not be continuum feasible
\cite[Remark~2.10]{DengDuality2026}, and an uncorrected quadrature optimum
need not be a lower bound on the continuum mean.

\begin{theorem}[Shape-independent mean-optimality certificate]
\label{thm:mean-general-certificate}
Let $\{D_i\}_{i=1}^{m}$ be a finite measurable partition of $\Omega$
into nonempty cells,
put $w_i=\mu(D_i)$, and choose closed relaxed targets satisfying
\begin{equation}
 \bigcup_{\omega\in D_i}B_\omega\subseteq\widehat B_i.
 \label{eq:mean-relaxation}
\end{equation}
Let $\underline J$ be a certified global lower bound for the finite
weighted first-hit problem with targets $\widehat B_i$, with no
terminal-horizon restriction.  If $\widehat\gamma$ is universally
feasible and has a validated evaluation
$|J(\widehat\gamma)-\widehat J|\leq\eta$, then
\begin{equation}
 \underline J\leq J_*\leq J(\widehat\gamma)
 \leq\widehat J+\eta.
 \label{eq:mean-certificate}
\end{equation}
Hence $\widehat\gamma$ is $\varepsilon$-optimal whenever
$\widehat J+\eta-\underline J\leq\varepsilon$.
This result requires neither convexity nor smoothness of the targets.
\end{theorem}
\begin{proof}
For every universally feasible $\gamma$ and every $\omega\in D_i$,
target inclusion gives
$\tau_\gamma(\widehat B_i)\leq\tau_\gamma(\omega)$.
Integrating over each cell and summing yields
\[
 \sum_i w_i\tau_\gamma(\widehat B_i)
 \leq\int_\Omega\tau_\gamma(\omega)\,d\mu(\omega).
\]
The lower bound for the finite problem is therefore a lower bound
for every feasible continuum cost and hence for $J_*$.  Universal
feasibility and the validated evaluation of $\widehat\gamma$ give
the upper inequalities and the asserted gap bound.
\end{proof}

A certified Hausdorff variation estimate, when available, permits
$\widehat B_i$ to be a suitable thickening of a representative target.
Every cell, including a zero mass cell, can retain its feasibility
constraint; alternatively zero mass cells may be omitted only in a
lower bound relaxation, not when claiming universal feasibility.
A lower bound obtained with an imposed horizon $H$ applies to
$J_{*,H}$ and need not apply to $J_*$.  The elementary bound
$\int_\Omega\operatorname{dist}(0,B_\omega)\,d\mu\leq J_*$ is
also available.  A dual bound for one fixed contact order certifies
only that subproblem; the lower certificate above must cover all
admissible contact orders.

\begin{corollary}[A constructive upper certificate for every bounded forest]
\label{cor:mean-diameter-completion}
Let $K$ be any nonempty bounded closed forest, let
$D=\operatorname{diam}(K)$, and let the scenario law be any probability
measure on starting points in $K$ and orientations.  For any path
prefix of length $\ell$, set
\[
 A_\ell=\int_0^\ell S_\gamma(s)\,ds,
 \qquad p_\ell=S_\gamma(\ell).
\]
Appending a straight segment of length $D$ in any fixed direction
produces a universally escaping path $\gamma^+$ and gives
\begin{equation}
 J(\gamma^+)\leq A_\ell+Dp_\ell.
 \label{eq:mean-general-completion}
\end{equation}
Thus validated upper bounds $A_\ell\leq\overline A_\ell$ and
$p_\ell\leq\overline p_\ell$, together with the lower certificate
of Theorem~\ref{thm:mean-general-certificate}, give
\begin{equation}
 \underline J\leq J_*\leq J(\gamma^+)
 \leq\overline A_\ell+D\overline p_\ell.
 \label{eq:mean-general-completion-certificate}
\end{equation}
\end{corollary}
\begin{proof}
Let $e$ be a unit vector in the chosen continuation direction.
For a surviving scenario the physical prefix endpoint $y$ lies in
$\operatorname{int}K$.  If the endpoint of the appended segment,
$y+DRe$, also lay in the interior, then a slightly farther point
on the same ray would belong to $K$ and would be at distance
greater than $D$ from $y\in K$, contradicting the definition of
diameter.  Continuity therefore gives a first boundary contact
within the appended distance $D$, including its endpoint.  Starts
on the boundary have already succeeded.  The case $D=0$ is
immediate.  Previously successful scenarios retain their first-hit
lengths, while every survivor travels at most $D$ farther.
Since $A_\ell$ is the expected travelled length truncated at
$\ell$, integration gives \eqref{eq:mean-general-completion}.
\end{proof}

The corollary does not assume convexity, connectedness, boundary
smoothness, or independence of position and orientation.  It supplies
an upper certificate for a general bounded forest using only a
prefix calculation and its remaining probability mass.

\begin{corollary}[A corrected finite-horizon lower certificate]
\label{cor:mean-horizon-certificate}
Under the assumptions of Corollary~\ref{cor:mean-diameter-completion},
let $H>D$.  Then
\begin{equation}
 \left(1-\frac DH\right)J_{*,H}\leq J_*\leq J_{*,H},
 \qquad
 0\leq J_{*,H}-J_*\leq\frac{D^2}{H}.
 \label{eq:mean-horizon-correction}
\end{equation}
In particular, if $b_{n,H}\leq\widehat v_{n,H}$ is a certified
global lower bound for a finite scenario-cell relaxation, then
\begin{equation}
 \max\left\{0,\left(1-\frac DH\right)b_{n,H}\right\}
 \leq J_*
 \leq\overline A_\ell+D\overline p_\ell.
 \label{eq:mean-bounded-forest-certificate}
\end{equation}
The upper bound refers to the explicit completed prefix of
Corollary~\ref{cor:mean-diameter-completion}.
\end{corollary}
\begin{proof}
Put $t=H-D>0$ and choose a complete path with
$J(\gamma)\leq J_*+\varepsilon$.  Truncate it at $t$, retaining
the whole path if it already finishes earlier.  The truncated mean
is at most $J(\gamma)$, and Markov's inequality gives
$S_\gamma(t)\leq J(\gamma)/t$.  Diameter completion has length
at most $H$, so
\[
 J_{*,H}\leq J(\gamma)+D S_\gamma(t)
 \leq\frac{H}{H-D}(J_*+\varepsilon).
\]
Letting $\varepsilon\downarrow0$ proves the first lower inequality
in \eqref{eq:mean-horizon-correction}.  The initial straight path
of length $D$ is feasible by horizon $H$, so $J_{*,H}\leq D$.
Consequently
$J_{*,H}-J_*\leq(D/H)J_{*,H}\leq D^2/H$.
Finally,
$b_{n,H}\leq\widehat v_{n,H}\leq J_{*,H}$ and nonnegativity of
$J_*$ give the corrected lower bound; the upper bound is
\eqref{eq:mean-general-completion-certificate}.
\end{proof}

Any certified upper bound for the diameter can replace $D$ in these
statements, with $H$ greater than that bound.  The factor $1-D/H$
is essential: an uncorrected finite horizon lower bound need not
bound $J_*$.  The required finite lower bound must cover all
admissible contact orders and is not supplied by a local or
fixed-order optimizer alone.

For an unbounded forest the diameter argument is unavailable; the general
certificate still applies whenever a universally feasible complete
path and a validated mean evaluation are supplied.  

\paragraph{Specialized support checks and error bounds.}

For strips and triangles, the integrated survival formulas give direct
continuity estimates without resolving individual tangencies. If two
$1$-Lipschitz rooted paths on $[0,H]$ differ by at most $\epsilon$ uniformly,
then their truncated mean functionals satisfy
\begin{equation}
 |J_{{\rm strip},H}(\gamma)-J_{{\rm strip},H}(\widetilde\gamma)|
 \leq2H\epsilon,\qquad
 |J_{\alpha,H}(\gamma)-J_{\alpha,H}(\widetilde\gamma)|
 \leq2H C_\alpha\epsilon,
 \quad C_\alpha=\frac{2+2\cos\alpha}{\sin\alpha}.
 \label{eq:mean-stability}
\end{equation}
This follows from the support estimate $|h_s-\widetilde h_s|\leq\epsilon$
and the Lipschitz constants $1$ and $2$ of $[1-z]_+$ and $[1-z]_+^2$
on $z\geq0$. The truncated functionals equal the full means when both
paths are complete by $H$. For an arbitrary unit-base triangle the same
argument gives
\[
 |J_{\alpha,\beta,H}(\gamma)-J_{\alpha,\beta,H}(\widetilde\gamma)|
 \leq2H C_{\alpha,\beta}\epsilon,
 \qquad
 C_{\alpha,\beta}=\frac1{\sin\alpha}+\frac1{\sin\beta}
       +\frac{\sin(\alpha+\beta)}{\sin\alpha\sin\beta}.
\]
Polygonal interpolation is therefore
consistent for these objectives. Any loss of terminal support feasibility
must still be repaired or checked separately, as in the support-based
recovery constructions of \cite{DengTriangles2026,DengDuality2026}.

For a polygonal strip path, a final hull with empty interior has minimum
width zero and is infeasible. Otherwise, testing its width at the edge
normals suffices to verify \eqref{eq:mean-stripfeasible}. For a polygonal
triangle path, the support switch angles, together with $0$, partition
the orientation circle.
On each resulting interval $G_T(\theta)=A\cos\theta+B\sin\theta\geq0$,
so $G_T''=-G_T\leq0$ and its minimum occurs at an interval endpoint.
Testing this finite list therefore verifies the all-angle terminal
condition geometrically. Validated arithmetic can turn these finite tests
into rigorous feasibility certificates.

For completeness, if the time integrals are exact, equally spaced angular
quadrature with $Q$ points has the conservative bounds
\begin{equation}
 |J_{{\rm strip},H}-J_{{\rm strip},H}^{(Q)}|
 \leq\frac{\pi H^2}{4Q},\qquad
 |J_{\alpha,H}-J_{\alpha,H}^{(Q)}|
 \leq\frac{\pi C_\alpha H^2}{2Q}.
 \label{eq:mean-quadraturebound}
\end{equation}
The respective angular domains are $[0,\pi)$ and $[0,2\pi)$.
At travelled time $s$, the angular Lipschitz constants of the survival
integrands are at most $2s$ and $2C_\alpha s$. Integrating the distance
to the nearest angular node over its Voronoi cell and then integrating
in $s$ proves \eqref{eq:mean-quadraturebound}.

%% file: sections/results.tex
\subsection{Numerical implementation}
The computations use the geometric scenario constraints of the earlier work
\cite{DengGeneral2025,DengStrip2026,DengTriangles2026} and replace the length
objective by first arrival expected length. 

For a fixed contact order and line branch, the weighted contact problem is a
second order cone program, solved with Clarabel~\cite{GoulartChen2024}; first
intersections, contact order, and active branches are then updated. Circle entry
uses disk neighborhoods, whereas circle exit uses successive supporting-half-plane
subproblems followed by direct intersection with the original circles. These
subproblems do not make the full optimization convex. For the line families,
contact order searches and a numerical parametrization of the observed deployment
and sweep provide alternative feasible candidates. Selection uses independent
first hit evaluation after continuous geometric completion. The first intersection
with either physical line determines escape in a paired line scenario.

For the full strip and triangles, path coordinates are optimized using
\mbox{L-BFGS-B}~\cite{ZhuEtAl1997} with analytic gradients. Cumulative segment vectors
and smooth displacement parametrizations are used to improve conditioning. 

We write $J$ for expected first hit length and $L$ for the length of the complete
delivered path, with worst first hit length $T\leq L$. Final means are evaluated
independently by geometric first hit integration and, for the strip and triangles,
shifted angular grids and independent survival calculations. 

\paragraph{Notation for the case formulations.}
The following programs make explicit the change of objective while retaining
the boundary constraints of the corresponding minimax problems
\cite{DengGeneral2025,DengStrip2026,DengTriangles2026}.
Unless stated otherwise, $\theta_j=2\pi j/N$ and
$u_\theta=(\cos\theta,\sin\theta)$. A contact $p_j=(x_j,y_j)$ is
assigned to scenario $j$; the permutation $a\in\mathfrak S_N$ specifies
its position in the traversal order. All finite contact programs optimize over
$a$ and $p_0,\ldots,p_{N-1}\in\mathbb R^2$. We use $A_N(a,p)$ from
\eqref{eq:mean-weighted}, with the stated scenario probabilities; equal
weights give \eqref{eq:mean-equalweights}. The factor $1/N$ does not
change a fixed-$N$ optimizer, but is necessary for a mean and its
continuum limit. Fixing $a=(0,\ldots,N-1)$ gives the prescribed-order
version of each program. By Theorem~\ref{thm:mean-finite}, equality with
the finite first-hit optimum concerns minimization over all orders;
an arbitrary contact chain must still be evaluated at its actual first
intersections, as in \eqref{eq:mean-overcount}.

For continuous optimization define
\begin{equation}
 \begin{split}
 \mathcal G=\{(L,\gamma):\;&0<L<\infty,\quad
 \gamma\in W^{1,\infty}([0,L];\mathbb R^2),\\
 &\gamma(0)=0,\quad\|\gamma'(s)\|=1\text{ for a.e. }s\}.
 \end{split}
 \label{eq:case-path-class}
\end{equation}
Here $s$ is travelled length and $L$ is a decision variable. The
continuous programs below use infima and impose universal completion
separately from the mean objective. Equivalently, for a rooted absolutely
continuous parametrization $q:[0,1]\to\mathbb R^2$ that meets every target,
the variational objective is
\begin{equation}
 J[q]=\int_0^1
   \mu\{\omega:q([0,t])\cap B_\omega=\varnothing\}\,
   \|q'(t)\|\,dt.
 \label{eq:case-parametric-objective}
\end{equation}
Thus each differential length is weighted by the probability still
awaiting first contact. The scenario angle and the path parameter are
independent variables. Passage from sampled global optima to a continuum
value uses the convergence hypotheses of
Section~\ref{sec:general-proof-certificate}; increasing $N$ does not by
itself establish convergence or global optimality of local numerical
iterates.

For a polygonal path with vertices $v_0=0,v_1,\ldots,v_m$, put
$d_k=v_k-v_{k-1}$ and $\ell_k=\|d_k\|$. Its prefix support at
fractional progress $t\in[0,1]$ along segment $k$ is
\begin{equation}
 H_{k,t}(u)=\max\left\{
       \max_{0\leq j<k}u\cdot v_j,\,
       u\cdot(v_{k-1}+td_k)\right\}.
 \label{eq:case-polygon-prefix}
\end{equation}
Segment arclength is $ds=\ell_k\,dt$. The number $m$ of path segments
is distinct from the number $N$ of scenarios and the number $Q$ of
orientation quadrature nodes. For the strip and triangles, the contact
grid formulations below specify the finite scenario models, while the
implemented support formulations integrate starting positions exactly.

\subsection{Search for one line/half-plane with unit distance}
The unknown line is $x\cos\theta+y\sin\theta=1$, with $\theta$ uniform on
$[0,2\pi)$.

For discrete formulation. Keeping the line-contact constraint of \cite{DengGeneral2025}, the mean
program is
\begin{equation}
 \begin{aligned}
 J_{{\rm line},N}=\operatorname*{minimize}_{a,p}\;&\frac1N\Bigg[
 N\sqrt{x_{a_0}^2+y_{a_0}^2}+\sum_{i=1}^{N-1}(N-i)
 \sqrt{(x_{a_i}-x_{a_{i-1}})^2+(y_{a_i}-y_{a_{i-1}})^2}
 \Bigg]\\
 \text{subject to}\quad
 &x_j\cos\theta_j+y_j\sin\theta_j=1,
 \quad j=0,\ldots,N-1.
 \end{aligned}
 \label{eq:case-line-discrete}
\end{equation}
where $a=(a_0,\ldots,a_{N-1})$ is a permutation. The segment coefficients are the numbers of sampled scenarios still
awaiting their assigned contacts, divided by $N$, and $N\to \infty $.

For continuous formulation. Let $h_s(u)=\max_{0\leq t\leq s}u\cdot\gamma(t)$, as in Section~2.3.
Since the path starts on the side $u_\theta\cdot\gamma(0)<1$,
the scenario survives precisely while $h_s(u_\theta)<1$. Therefore
\begin{equation}
 \begin{aligned}
 J_{{\rm line},*}
 &=\inf_{(L,\gamma)\in\mathcal G}
 \frac1{2\pi}\int_0^L\int_0^{2\pi}
 \mathbf 1_{\{h_s(u_\theta)<1\}}\,d\theta\,ds,\\
 &\hspace{12mm}\text{subject to }h_L(u_\theta)\geq1
 \quad\text{for every }\theta\in[0,2\pi).
 \end{aligned}
 \label{eq:case-line-continuous}
\end{equation}
Equivalently the objective is
$(2\pi)^{-1}\int_0^{2\pi}\tau_\gamma(\theta)\,d\theta$, where
$\tau_\gamma(\theta)=\inf\{s:u_\theta\cdot\gamma(s)=1\}$.
The terminal condition is equivalent to containment of the unit disk in
the convex hull of the completed path, and does not impose a contact order.

For numerical result, the calculation gives
\[
 J=\JLine,\qquad L=\LLine.
\]
The path's convex hull contains the unit disk, which verifies escape for every
line orientation. First hit integration is split at changes of the active segment,
where the arrival time function can jump. This model is expected disk inspection,
and the value agrees with Georgiou's reported average
disk-inspection value
\cite{Georgiou2026,Georgiou2025Full}. The path has an initial straight deployment
followed by an outward sweep; its comparison with Isbell's minimax path is discussed
in Section~\ref{sec:discussion}.
\input{sections/fig_line_average.tex}

\subsection{Search for a circle from exterior}
The possible circles have centers $(\cos\theta,\sin\theta)$ and radius $r=0.5$,
with uniform center direction and start at the origin. The task is to enter the
unknown target disk.

For discrete formulation. For $c_j=u_{\theta_j}$ and $r=1/2$, the prescribed boundary contacts give
\begin{equation}
 \begin{aligned}
 J_{{\rm entry},N}(r)
 &=\operatorname*{minimize}_{a,p} A_N(a,p),\\
 \text{subject to}\quad
 &(x_j-\cos\theta_j)^2+(y_j-\sin\theta_j)^2=r^2,
 \qquad j=0,\ldots,N-1.
 \end{aligned}
 \label{eq:case-entry-discrete}
\end{equation}
These are the same circle constraints as in \cite{DengGeneral2025}, with
the normalized latency objective replacing total path length.
For entry, replacing each circle by its closed disk gives the same finite
global first hit value: any path entering a disk first crosses its boundary.
The disk version permits the convex fixed order subproblems used numerically.

For continuous formulation. Define the minimum distance from the actual path prefix to a center by
\[
 d_s(\theta)=\min_{0\leq t\leq s}
                 \|\gamma(t)-u_\theta\|.
\]
For $0<r<1$, the origin is outside every target disk, and
$\tau_\gamma^{\rm in}(\theta;r)=\inf\{s:d_s(\theta)\leq r\}$.
The unrestricted continuous program is
\begin{equation}
 \begin{aligned}
 J_{{\rm entry},*}(r)
 &=\inf_{(L,\gamma)\in\mathcal G}
 \frac1{2\pi}\int_0^L\int_0^{2\pi}
 \mathbf1_{\{d_s(\theta)>r\}}\,d\theta\,ds,\\
 &\hspace{12mm}\text{subject to }d_L(\theta)\leq r
 \quad\text{for every }\theta\in[0,2\pi).
 \end{aligned}
 \label{eq:case-entry-continuous}
\end{equation}
The objective also equals
$(2\pi)^{-1}\int_0^{2\pi}\tau_\gamma^{\rm in}(\theta;r)\,d\theta$.
The prefix in $d_s$ is the actual trace: replacing it by its convex hull
can falsely declare a disk to have been reached.

For numerical result, the path has
\[
 J=\JCircleEntry,\qquad L=\LCircleEntry.
\]
A straight deployment is followed by a curved search portion and a checked terminal
continuation. The curve in Figure~\ref{fig:circle_exterior} is evaluated by its actual
first intersection with every rotated disk. Continuous angular coverage leaves no unresolved
orientation.
\input{sections/fig_circle_exterior.tex}

\subsection{Search for a circle from interior}
The circle centers again lie on the unit circle, while the forest radius is
$r=1.2$. Thus the start is known to be at distance one from the center, whose
direction is uniform and unknown.

For discrete formulation, the finite program retains the circle equations,
\begin{equation}
 \begin{aligned}
 J_{{\rm exit},N}(r)
 &=\operatorname*{minimize}_{a,p} A_N(a,p),\\
 \text{subject to}\quad
 &(x_j-\cos\theta_j)^2+(y_j-\sin\theta_j)^2=r^2,
 \qquad j=0,\ldots,N-1.
 \end{aligned}
 \label{eq:case-exit-discrete}
\end{equation}
The identical algebraic boundary equation describes a different event
from entry because the starting point lies inside every disk when $r>1$.

For continuous formulation. Put
\[
 D_s(\theta)=\max_{0\leq t\leq s}
                  \|\gamma(t)-u_\theta\|,
 \qquad
 \tau_\gamma^{\rm out}(\theta;r)
   =\inf\{s:D_s(\theta)\geq r\}.
\]
The exact continuous program is
\begin{equation}
 \begin{aligned}
 J_{{\rm exit},*}(r)
 &=\inf_{(L,\gamma)\in\mathcal G}
 \frac1{2\pi}\int_0^L\int_0^{2\pi}
 \mathbf1_{\{D_s(\theta)<r\}}\,d\theta\,ds,\\
 &\hspace{12mm}\text{subject to }D_L(\theta)\geq r
 \quad\text{for every }\theta\in[0,2\pi).
 \end{aligned}
 \label{eq:case-exit-continuous}
\end{equation}
Equivalently its objective is the angular mean of
$\tau_\gamma^{\rm out}(\theta;r)$. The maximum is over the full prefix,
so a later return to the disk does not undo an earlier escape.

For numerical result, the result is
\[
 J=\JCircleExit,\qquad L=\LCircleExit.
\]
The mean uses the positive circle exit root on each active segment, and all original
rotated circles are checked directly. Figure~\ref{fig:circle_interior} shows a curved
candidate. This does not contradict straight line optimality for a uniformly
random start in a disk~\cite{TreebyWang2026}, because the starting distribution here
is conditioned on a fixed distance from the center.
\input{sections/fig_circle_interior.tex}

\subsection{Search for one point with given distance 1}
The target is uniformly distributed on the unit circle.

For discrete formulation, the target constraints fix the contact locations, leaving their order
as the discrete decision:
\begin{equation}
 \begin{aligned}
 J_{{\rm point},N}
 &=\operatorname*{minimize}_{a,p} A_N(a,p),\\
 \text{subject to}\quad
 &x_j=\cos\theta_j,\qquad y_j=\sin\theta_j,
 \qquad j=0,\ldots,N-1.
 \end{aligned}
 \label{eq:case-point-discrete}
\end{equation}

For continuous formulation. Let $V_s=\{\theta\in[0,2\pi):u_\theta\in\gamma([0,s])\}$ and let
$|V_s|$ denote its one-dimensional angular measure. The continuum problem is
\begin{equation}
 \begin{aligned}
 J_{{\rm point},*}
 &=\inf_{(L,\gamma)\in\mathcal G}
       \int_0^L\left(1-\frac{|V_s|}{2\pi}\right)\,ds,\\
 &\hspace{12mm}\text{subject to }u_\theta\in\gamma([0,L])
 \quad\text{for every }\theta\in[0,2\pi).
 \end{aligned}
 \label{eq:case-point-continuous}
\end{equation}
This is the angular mean of
$\tau_\gamma(\theta)=\inf\{s:\gamma(s)=u_\theta\}$.
Universal contact is required for every target point, including sets of
zero angular measure; a finite polygon through sampled points alone does
not satisfy the continuous constraint.

For numerical result, the numerical
calculations favor cyclic ordering of the sampled targets after a radial
deployment. The delivered continuum path completes the circle using actual arcs,
whose first-arrival lengths give
\[
 J=1+\pi=\JPoint,\qquad L=1+2\pi=\LPoint.
\]
Figure~\ref{fig:point_target} depicts this path. 
\input{sections/fig_point_target.tex}

\subsection{Search for two lines from angle bisector in the middle}
Let $\delta$ be the angle between the two outward normals, with each line at
perpendicular distance $1/2$ from the start, and rotate the pair uniformly.
For $0<\delta<\pi$, the start lies on the angle bisector and the interior angle
of the wedge containing it is $\varphi=\pi-\delta$. The case
$\delta=90^\circ$ gives perpendicular lines; at $\delta=180^\circ$, the
boundaries are parallel at separation one and the starting point is their
midpoint. Escape occurs at the first contact with either line. Each scenario's
probability is therefore removed at that first contact; counting the two lines
separately would give an incorrect expected length objective.

For discrete formulation. Set $n_i^\pm=u_{\theta_i\pm\delta/2}$ for equally weighted orientations
$\theta_i=2\pi i/N$, $i=0,\ldots,N-1$.  A scenario is the entire pair of
lines, and its selected contact may lie on either member.  The finite
problem is
\begin{equation}
 \begin{aligned}
  \operatorname*{minimize}_{a,p}
       &\quad A_N(a,p)\\
  \text{subject to }&
  \left(n_i^+\cdot p_i-\tfrac12\right)
  \left(n_i^-\cdot p_i-\tfrac12\right)=0,
  \quad i=0,\ldots,N-1.
 \end{aligned}
 \label{eq:case-pair-discrete}
\end{equation}
Equivalently one may introduce a binary choice of the contacted line in
each scenario.  One probability weight is attached to the pair, not to
each line separately.

For continuous formulation. With
$M_s(\theta;\delta)=\max\{h_s(u_{\theta+\delta/2}),
h_s(u_{\theta-\delta/2})\}$, the continuous program is
\begin{equation}
 \begin{aligned}
  \inf_{(L,\gamma)\in\mathcal G}&\quad
    \frac1{2\pi}\int_0^{2\pi}\int_0^{L}
      \mathbf1_{\{M_s(\theta;\delta)<1/2\}}\,ds\,d\theta\\
  \text{subject to }&\quad
    M_{L}(\theta;\delta)\geq\tfrac12
    \quad\text{for every }\theta\in[0,2\pi).
 \end{aligned}
 \label{eq:case-pair-continuous}
\end{equation}
Its integrand is survival until the first contact with either line.
The same formulas cover $\delta=\pi/2$ and $\delta=\pi$; in the latter
case the two normals are opposite and the pair is periodic in $\theta$
with period $\pi$.  The normalized integral above remains valid despite
that duplicate parametrization.  These are the same contact and coverage
constraints as in the minimax formulation, with first arrival mean
replacing complete path length.

As for numerical results, the six refined means, indexed by normal separation in degrees, are
\[
\begin{aligned}
 J_{30}&=\JWedgeThirty,& J_{60}&=\JWedgeSixty,&
 J_{90}&=\JPerpendicular,\\
 J_{120}&=\JWedgeOneTwenty,& J_{150}&=\JWedgeOneFifty,&
 J_{180}&=\JMidpoint.
\end{aligned}
\]
The perpendicular and parallel cases have complete path lengths
$L_{90}=\LPerpendicular$ and $L_{180}=\LMidpoint$, respectively.
Figure~\ref{fig:two_lines} presents all six paths.
The mean decreases over these sampled normal separations, consistently with greater
separation of the two escape directions. For the parallel case, the symmetrized terminal
hull $\operatorname{conv}(C_L\cup(-C_L))$ contains the disk of radius $1/2$.
\input{sections/fig_two_lines.tex}

\subsection{Unit strip with unknown starting point and orientation}
The transverse starting coordinate is uniform on $[0,1]$, independently of a
uniform strip-normal angle on $[0,\pi)$. Longitudinal translation does not affect
escape, so no uniform distribution over an infinite area is required. Under this
prior, also used by Finch and Shonder~\cite{FinchShonder2016}, the
optimization is as follows.

For discrete formulation. Write a sampled scenario as $(z_i,\theta_i)$, where $z_i\in[0,1]$ is the
starting transverse coordinate and $\theta_i\in[0,\pi)$ is the strip-normal
angle.  The two boundary lines in path coordinates are
$u_{\theta_i}\cdot p=-z_i$ and
$u_{\theta_i}\cdot p=1-z_i$.  Choose $P$ offsets $z_r$ with quadrature weights $\nu_r>0$, $\sum_r\nu_r=1$,
and $Q$ equally spaced normal angles.  Flatten $i=(r,q)$, set $N=PQ$,
and assign $w_i=\nu_r/Q$.  For uniform midpoint offsets,
$z_r=(r+1/2)/P$ and $\nu_r=1/P$.  The finite program is
\begin{equation}
 \begin{aligned}
  \operatorname*{minimize}_{a,p}
       &\quad A_N(a,p)\\
  \text{subject to }&\quad
   u_{\theta_i}\cdot p_i\in\{-z_i,1-z_i\},
   \quad i=0,\ldots,N-1.
 \end{aligned}
 \label{eq:case-strip-discrete}
\end{equation}
For an equal-weight product grid, $N$ is the total number of
position--orientation pairs, and the coefficients of the segment lengths
are $(N-i)/N$ as in \eqref{eq:mean-equalweights}.

For continuous formulation. Let
$W_s(\theta)=h_s(u_\theta)+h_s(-u_\theta)$.  Integration over $z$ gives
the continuous program
\begin{equation}
 \begin{aligned}
  \inf_{(L,\gamma)\in\mathcal G}&\quad
    \frac1\pi\int_0^\pi\int_0^{L}
           [1-W_s(\theta)]_+\,ds\,d\theta\\
  \text{subject to }&\quad W_{L}(\theta)\geq1
        \quad\text{for every }\theta\in[0,\pi).
 \end{aligned}
 \label{eq:case-strip-continuous}
\end{equation}
This is the mean of the first boundary contact lengths over both unknown
position and direction.

For polygonal implementation, put
$W_{k,t}(\theta)=H_{k,t}(u_\theta)+H_{k,t}(-u_\theta)$ and
$\theta_q=\pi(q+\eta)/Q$, $q=0,\ldots,Q-1$, where $0\leq\eta<1$.
The finite dimensional objective used for path optimization is
\begin{equation}
 \operatorname*{minimize}_v\widehat J_{{\rm strip},m,Q}(v)
 =\frac1Q\sum_{q=0}^{Q-1}\sum_{k=1}^m\ell_k
      \int_0^1[1-W_{k,t}(\theta_q)]_+\,dt,
 \label{eq:case-strip-polygon}
\end{equation}
with $v_0=0$ and $W_{m,1}(\theta)\geq1$ for every $\theta\in[0,\pi)$. This has finitely many path variables and a continuum of terminal constraints.  Guaranteed
continuations and the continuous completion checks described above retain
this constraint; satisfying it only at the quadrature nodes would not
certify escape at every orientation.  Each inner integral is evaluated
exactly after splitting at support switches and at $W_{k,t}=1$.

For numerical result, the path has
\[
 J=\JStrip,\qquad L=\LStrip.
\]
The initial straight deployment is followed by a curved turn and a terminal
continuation, as shown in Figure~\ref{fig:strip_results}. Its survival satisfies
$S(0)=1$, $S(L)=0$, and $\int_0^L S(s)\,ds=J$.

The published three-segment construction has mean $0.8835534788$ under the same
prior~\cite{FinchShonder2016}, so the present path provides a smaller numerical
upper bound. The lower mean than in the midpoint-strip experiment is compatible
with the different priors: uniform transverse position assigns positive weight to
starts close to either boundary.
\input{sections/fig_strip_results.tex}

\subsection{Unit base isosceles triangles}
The equal base angles are
$\alpha=15^\circ,30^\circ,45^\circ,60^\circ,70^\circ,80^\circ$. The side joining
them has length one and the height is $H=\tfrac12\tan\alpha$. Starting position is
uniform in area and orientation is independently uniform on $[0,2\pi)$.

For discrete formulation. For $K_\alpha$ as in Section~2.3, define the outward normals and offsets
\[
 n_0=(0,-1),\quad n_1=(-\sin\alpha,\cos\alpha),\quad
 n_2=(\sin\alpha,\cos\alpha),\qquad
 (b_0,b_1,b_2)=(0,0,\sin\alpha).
\]
Partition $K_\alpha$ into $P$ measurable cells $E_r$ of positive area,
choose $\xi_r\in E_r$, and set $\nu_r=|E_r|/|K_\alpha|$.  Combine these
with $Q$ equally spaced physical orientations $\psi_q=2\pi q/Q$,
flatten $i=(r,q)$, and put $N=PQ$.  The probability weights are
$w_i=\nu_r/Q$, approximating $dx\,d\psi/(2\pi|K_\alpha|)$.
Write $(\xi_i,\psi_i)=(\xi_r,\psi_q)$ for $i=(r,q)$.
Here $R_{\psi_i}$ sends path coordinates to the displayed triangle.  The finite boundary-contact program is
\begin{equation}
 \begin{aligned}
  \operatorname*{minimize}_{a,p}
       &\quad A_N(a,p)\\
  \text{subject to }&\quad
    z_i=\xi_i+R_{\psi_i}p_i,\\
   &n_j\cdot z_i\leq b_j\quad(j=0,1,2),\\
   &\prod_{j=0}^2(b_j-n_j\cdot z_i)=0
       \quad(i=0,\ldots,N-1).
 \end{aligned}
 \label{eq:case-triangle-discrete}
\end{equation}
The inequalities keep the contact on the actual side segments, and the
zero product requires at least one active side.  Equal-area starting cells
and equally spaced orientations give equal scenario weights; an arbitrary
spatial grid generally requires unequal area weights.

For continuous formulation. Using $G_s(\theta;\alpha)$ from \eqref{eq:mean-triG}, the corresponding
continuous optimization is
\begin{equation}
 \begin{aligned}
  \inf_{(L,\gamma)\in\mathcal G}&\quad
    \frac1{2\pi}\int_0^{2\pi}\int_0^{L}
        [1-G_s(\theta;\alpha)]_+^2\,ds\,d\theta\\
  \text{subject to }&\quad
       G_{L}(\theta;\alpha)\geq1
       \quad\text{for every }\theta\in[0,2\pi).
 \end{aligned}
 \label{eq:case-triangle-continuous}
\end{equation}
The starting position has been integrated exactly through its surviving
area fraction.

For polygonal implementation. Replace each $h_s$ in
\eqref{eq:mean-triG} by $H_{k,t}$ and denote the result by
$G_{k,t}(\theta;\alpha)$.  For
$\theta_q=2\pi(q+\eta)/Q$, the finite-dimensional path objective is
\begin{equation}
 \widehat J_{\alpha,m,Q}(v)
   =\frac1Q\sum_{q=0}^{Q-1}\sum_{k=1}^m\ell_k
      \int_0^1[1-G_{k,t}(\theta_q;\alpha)]_+^2\,dt,
 \qquad \min_v\widehat J_{\alpha,m,Q}(v),
 \label{eq:case-triangle-polygon}
\end{equation}
subject to $v_0=0$ and the all-orientation terminal condition
$G_{m,1}(\theta;\alpha)\geq1$ for every $\theta\in[0,2\pi)$.
This has finitely many path variables and a continuum of terminal constraints.  The inner integrals are piecewise
quadratic before integration and are evaluated exactly across their
support-switch and completion events. The program is instantiated
separately for the six base angles. Figure~\ref{fig:triangle_paths} displays each forest and its escape path.
\input{sections/fig_triangle_paths.tex}

The mean increases over the sampled angles from $\JTriangleFifteen$ to
$\JTriangleEighty$, while the complete path length increases from
$\LTriangleFifteen$ to $\LTriangleEighty$. The narrow $15^\circ$ and $30^\circ$ cases have a pronounced
turn after the initial deployment; the $45^\circ$, $60^\circ$, and $70^\circ$
candidates have long nearly straight portions and smaller terminal bends, whereas
a broader sweep reappears at $80^\circ$. 

%% file: sections/fig_line_average.tex
\begin{figure}[H]
\centering
\includegraphics[width=0.44\textwidth]{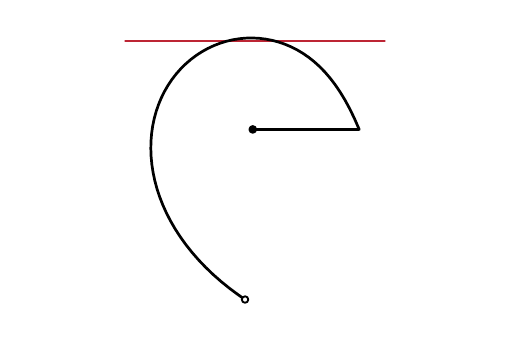}
\caption{Shortest expected escape path for line at unit distance. The red line is one possible boundary placement, and the black curve is the escape path.}\label{fig:line_average}
\end{figure}

%% file: sections/fig_circle_exterior.tex
\begin{figure}[H]
\centering
\includegraphics[width=0.44\textwidth]{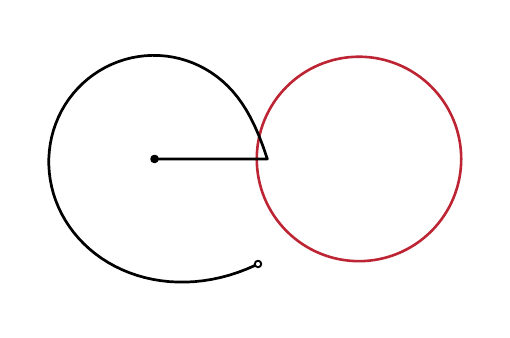}
\caption{Search from the exterior of a circle. The red circle is a representative target placement, the solid black dot is the start, and the black curve is the escape path.}\label{fig:circle_exterior}
\end{figure}

%% file: sections/fig_circle_interior.tex
\begin{figure}[H]
\centering
\includegraphics[width=0.44\textwidth]{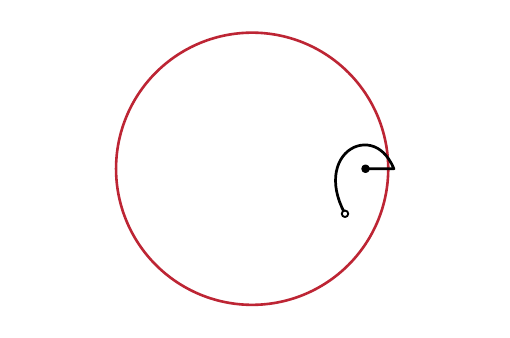}
\caption{Search from the interior of a circle when the starting distance from its center. The red circle shows a forest placement and the black curve the path.}\label{fig:circle_interior}
\end{figure}

%% file: sections/fig_point_target.tex
\begin{figure}[H]
\centering
\includegraphics[width=0.44\textwidth]{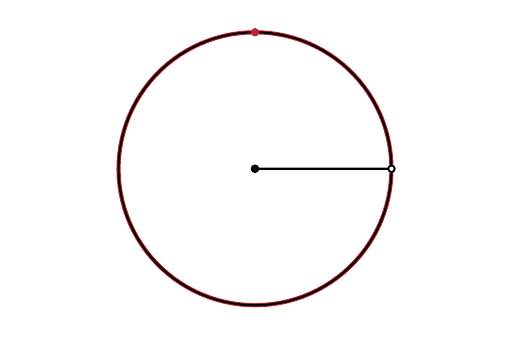}
\caption{Search path for a point at unit distance. The red circle is the locus of possible targets, and the black path consists of a radial segment followed by a full circular search. }\label{fig:point_target}
\end{figure}

%% file: sections/fig_two_lines.tex
\begin{figure}[H]
\setcounter{subfigure}{0}
\centering
\begin{subfigure}[t]{0.310\textwidth}
\centering
\includegraphics[width=\linewidth]{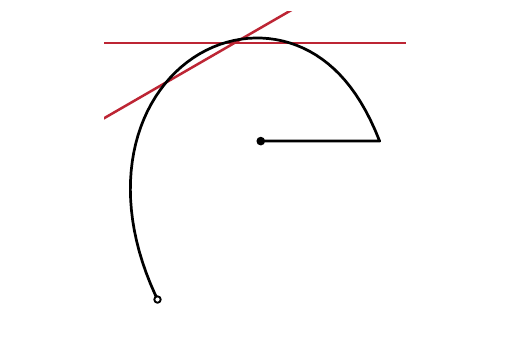}
\caption{$\delta=30^\circ$, $\varphi=150^\circ$.}
\end{subfigure}
\hfill
\begin{subfigure}[t]{0.310\textwidth}
\centering
\includegraphics[width=\linewidth]{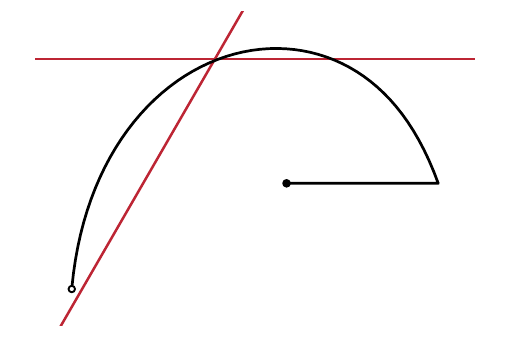}
\caption{$\delta=60^\circ$, $\varphi=120^\circ$.}
\end{subfigure}
\hfill
\begin{subfigure}[t]{0.310\textwidth}
\centering
\includegraphics[width=\linewidth]{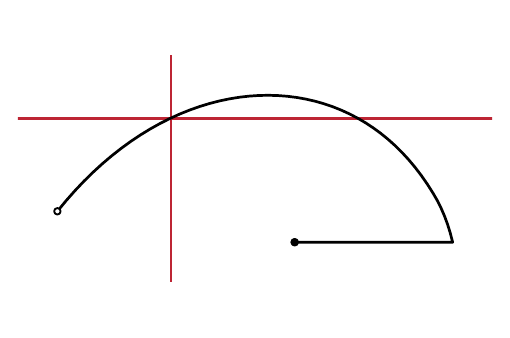}
\caption{$\delta=90^\circ$.}
\end{subfigure}
\par\medskip
\begin{subfigure}[t]{0.310\textwidth}
\centering
\includegraphics[width=\linewidth]{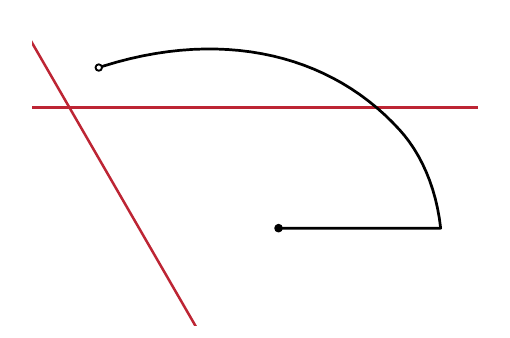}
\caption{$\delta=120^\circ$, $\varphi=60^\circ$.}
\end{subfigure}
\hfill
\begin{subfigure}[t]{0.310\textwidth}
\centering
\includegraphics[width=\linewidth]{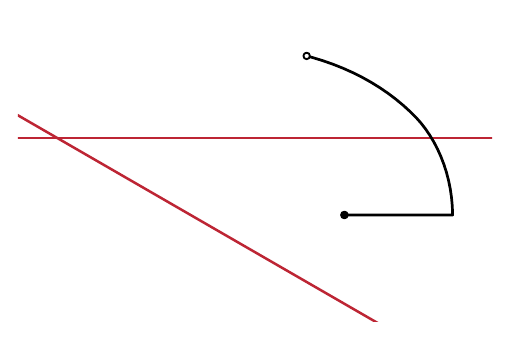}
\caption{$\delta=150^\circ$, $\varphi=30^\circ$.}
\end{subfigure}
\hfill
\begin{subfigure}[t]{0.310\textwidth}
\centering
\includegraphics[width=\linewidth]{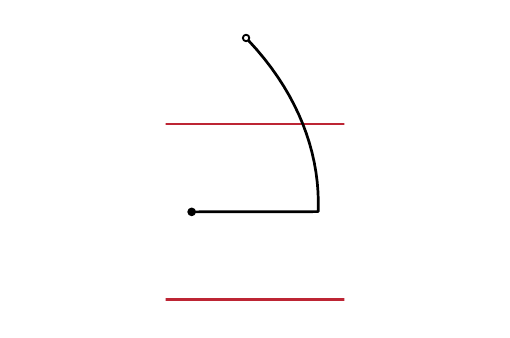}
\caption{$\delta=180^\circ$.}
\end{subfigure}
\caption{Paired-line searches in increasing outward-normal separation $\delta$. Each boundary lies at distance $1/2$ from the start. For nonparallel pairs the interior wedge angle is $\varphi=180^\circ-\delta$. The parallel pair in (f) is the unit strip with a known midpoint start. }\label{fig:two_lines}
\end{figure}

%% file: sections/fig_strip_results.tex
\begin{figure}[H]
\centering
\includegraphics[width=0.485\textwidth]{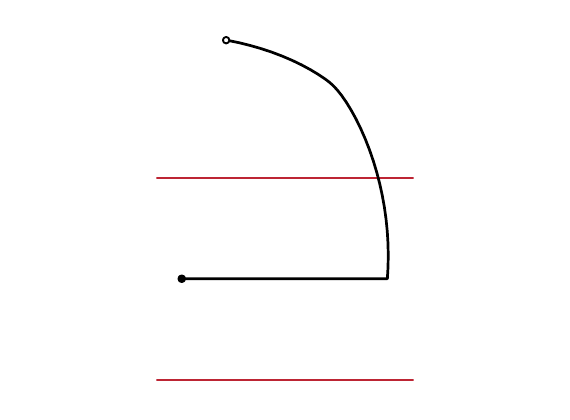}
\caption{The full unit strip with unknown position and orientation. The starting transverse position is uniform on $[0,1]$, independently of the uniform orientation. }\label{fig:strip_results}
\end{figure}

%% file: sections/fig_triangle_paths.tex
\begin{figure}[H]
\setcounter{subfigure}{0}
\centering
\begin{subfigure}[t]{0.320\textwidth}
\centering
\includegraphics[width=\linewidth]{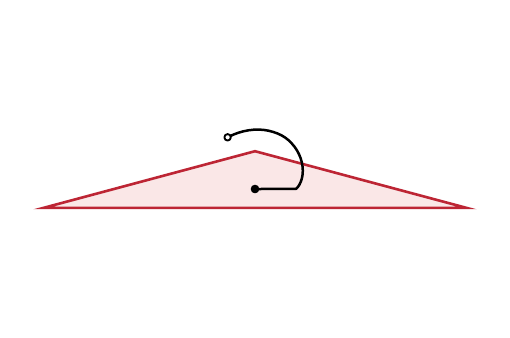}
\caption{$\alpha=15^\circ$}
\end{subfigure}
\hfill
\begin{subfigure}[t]{0.320\textwidth}
\centering
\includegraphics[width=\linewidth]{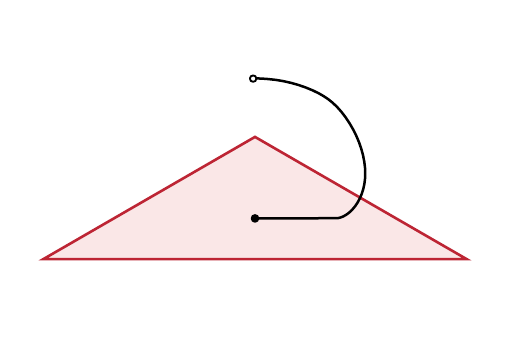}
\caption{$\alpha=30^\circ$}
\end{subfigure}
\hfill
\begin{subfigure}[t]{0.320\textwidth}
\centering
\includegraphics[width=\linewidth]{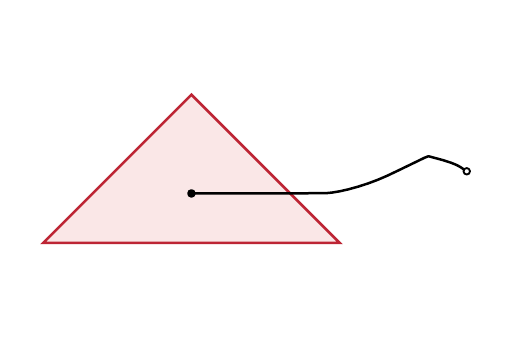}
\caption{$\alpha=45^\circ$}
\end{subfigure}
\par\medskip
\begin{subfigure}[t]{0.320\textwidth}
\centering
\includegraphics[width=\linewidth]{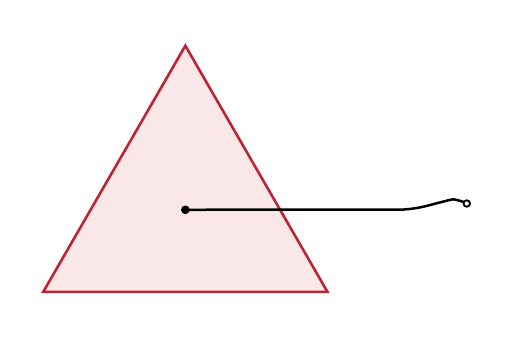}
\caption{$\alpha=60^\circ$}
\end{subfigure}
\hfill
\begin{subfigure}[t]{0.320\textwidth}
\centering
\includegraphics[width=\linewidth]{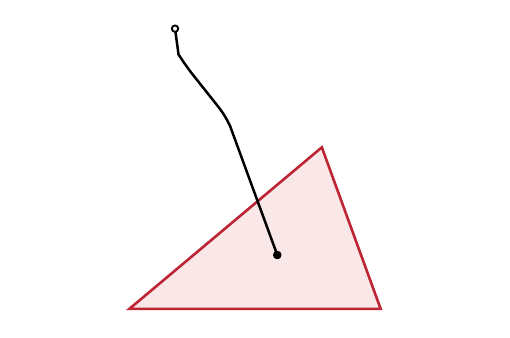}
\caption{$\alpha=70^\circ$}
\end{subfigure}
\hfill
\begin{subfigure}[t]{0.320\textwidth}
\centering
\includegraphics[width=\linewidth]{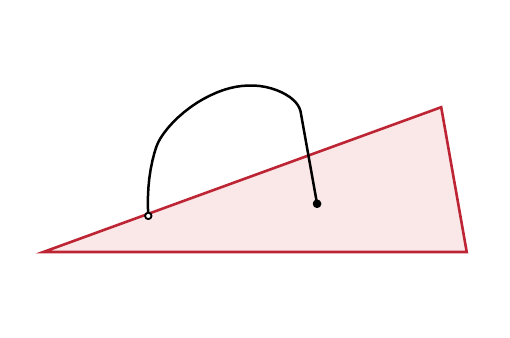}
\caption{$\alpha=80^\circ$}
\end{subfigure}
\caption{Unit-base isosceles triangles and escape paths. Black is the escape path. Starting position is uniform in area.}\label{fig:triangle_paths}
\end{figure}

%% file: sections/discussion.tex
\subsection{Change from terminal length to arrival latency}
The shortest expected criterion changes the allocation of travel along a path. A segment traversed in early stage while a large fraction of scenarios remain unresolved is expensive; the same length In later stage after nearly all scenarios have escaped has little effect on
$J$. In the discrete formulation this is expressed by the descending coefficients
of the segment lengths. In the continuum it is expressed by the survival
identity $J=\int S(s)\,ds$. Minimizing the worst first hit time $T$ controls completion;
minimizing $J$ controls the area under the whole survival curve. Neither the
total path length alone nor the geometry of the final hull records that area.

The line case makes the distinction quantitative without changing the scenario
prior. Isbell's minimax path has
\[
L_{\mathrm{I}}
= 1 + \sqrt{3} + \frac{7\pi}{6}
= 6.397242236757,
\qquad
J_{\mathrm{I}}
= \frac{5}{2\sqrt{3}} + \frac{91\pi}{144} + \frac{\log 6}{2\pi}
= 3.713855073477,
\]
where the mean is evaluated using the expression given by Conley and
Georgiou~\cite{ConleyGeorgiou2025}. It consists of an initial segment, a tangent
segment, a unit circle arc, and a final tangent segment. Our 
arverage optimized line path lowers the mean by approximately $\LineMeanReduction\%$, while its
terminal length is approximately $\LineLengthIncrease\%$ larger. The improvement comes from
earlier escape for sufficiently much probability mass, despite later completion
for some orientations. The auxiliary unit disk describes the path geometry
of the line family.

The computed mean improvement is obtained by changing the path geometry; unit
speed remains fixed. The observed line sweep stays outside the auxiliary disk
after deployment, consistently with the geometry described in
\cite{Georgiou2026}. The point target calculation retains the familiar radial
deployment and circular traversal. These examples show how the numerical
response to a change of objective depends on the geometry of the target family.

The paired line paths similarly balance rapid resolution of common
orientations against a later completion of the remaining orientations. For the conditional circle problems, the earlier length-oriented constructions
contain straight segments and circular arcs \cite{DengGeneral2025}.
The unequal latency weights change the balance at successive contacts, so
constant curvature need not persist in the average oriented sweep. For the unknown position unit strip, the classical minimax trajectory has length
approximately $2.278292$ and consists of four straight segments and two circular
arcs~\cite{DengStrip2026,FinchWetzel2004}. The average optimized path has
the larger terminal length $\LStrip$. 

For the equilateral triangle, the minimax path is the three-segment Besicovitch
zigzag of length $0.9819805061$
\cite{MovshovichWetzel2011}. The mean candidate is nearly straight,
with terminal length $\LTriangleSixty$. Evaluation of this reference path under the same uniform-area and uniform-orientation
prior gives $J_{\rm B}=0.3044070733$.
The candidate therefore lowers the mean by approximately $\TriangleMeanReduction\%$
while increasing complete length by approximately $\TriangleLengthIncrease\%$. Its shape
illustrates that a path
designed to prevent any placement of the whole curve inside the forest can be
substantially different from one designed to make most first exits early.

\subsection{Geometry of path prefixes and surviving placements}
The escape universal cover interpretation remains valid as a feasibility
statement. What no longer suffices for the objective
is a single terminal cover or noncontainment calculation. For a convex forest
$K$ and a path prefix, define the admissible set of surviving starts by
\[
 A_s(R)=\bigcap_{0\leq u\leq s}(K-R\gamma(u)).
\]
For uniform area starts its normalized area, averaged over rotations, is the
survival probability. Since $K$ is convex, the intersection is unchanged when
the prefix is replaced by its convex hull. This supplies a useful geometric
analogue of the minimax viewpoint: mean minimization reduces the area under the
curve of surviving placement volumes over all prefix lengths. 

For a nonconvex forest, the exact surviving set instead retains the entire
ordered prefix through
\[
 A_s^{\circ}(R)=\bigcap_{0\leq u\leq s}
       (\operatorname{int}K-R\gamma(u)).
\]
Its probability mass, averaged over orientations, gives the survival function.
Replacing a prefix by its convex hull can incorrectly count an indentation or
a hole as already reached.
The first boundary contact is decisive even if the path later re-enters the
forest.

For the strip, $A_s$ reduces to an interval and its length is
$[1-w_s(\theta)]_+$. For a triangle the surviving region is a smaller homothetic
triangle, giving the square $[1-G_s(\theta)]_+^2$. The different powers have a
direct probabilistic meaning: an interval shrinks in one transverse dimension,
whereas triangle area shrinks in two dimensions. These formulas explain both
the efficient exact segment integration and the sensitivity to path order.

They also explain the numerical difficulty of a nearly completed path. Once
$G_s$ is close to one, the triangle's remaining probability is quadratic in the
support deficit. A conspicuous terminal detour can therefore be nearly
invisible to the mean objective. 

For the convex forest escape models, the whole prefix hull determines survival;
its rate of expansion depends on how the path reaches its extreme points. In these convex exit models, travel inside the
existing prefix hull creates no new escape events. Such travel can still be
needed to reach a useful later position, so it cannot be deleted without
checking the resulting connection. The variational problem balances the cost
of this travel against the probability mass subsequently removed.

\subsection{Connections with latency optimization and geometric optics}
For finitely many target states, the objective is a weighted sum of first arrival
times. This is the defining structure of minimum latency or traveling repairman
optimization~\cite{BlumEtAl1994}. In the present problem the targets are
boundary neighborhoods rather than fixed service points, and one physical
point may resolve several scenarios. The geometric contact choices and the
order in which scenarios are first resolved are coupled. Consequently, total path length is replaced by a latency formulation, with the remaining scenario probability multiplying each traveled segment.

There is also a cover interpretation. Although there is no previous escape-cover duality discuss in \cite{FinchWetzel2004} \cite{DengGeneral2025}. On a finite scenario discretization,
fix a collection of inspection actions, such as candidate segments. Each action
resolves a subset of scenarios. The probability of the union of these resolved
subsets is a monotone submodular set function.
This connects the objective to sequential coverage and submodular search. The connection is
useful for designing order searches and for separating geometric coverage from
the cost of reaching the next useful position.

For orientation-only models, uniformly randomizing a path's initial rotation
makes its expected cost the same for every fixed hidden orientation. That
cost is exactly the deterministic path's uniform orientation mean
\cite{ConleyGeorgiou2025}. This supplies a minimax interpretation involving
randomized strategies, while preserving the distinction from worst path
length. 

The weighted contact costs also connect with the geometric optics viewpoint
in average disk inspection~\cite{Georgiou2026,Georgiou2025Full}. At a smooth
contact with fixed adjacent segments and fixed visit order, the numerical
stationarity condition balances tangential probability weighted directions.
Such a local balance is useful for checking an optimizer.
The computations here therefore use first hit evaluation and explicit escape
checks independently of any optical interpretation.

\subsection{Scope, uncertainty models, and higher dimensional extensions}
The choice of prior is part of the mathematical problem. In particular, the
circle-exit experiments average orientations of a fixed center distance start;
the triangle experiments average area and orientation; and the strip averages
its transverse coordinate and normal angle. These models cannot be interchanged
when applying an optimality theorem or comparing numerical values.

The method extends to $\mathbb R^d$ by replacing rotations in the
plane with rotations in $SO(d)$, area with volume, and planar boundaries with
hypersurfaces. The finite weighted latency identity and the survival integral
are dimension independent. For convex bodies the surviving start set is still
an intersection of translates, and support functions again represent half-space
constraints. For a $d$-simplex, equation~\eqref{eq:mean-simplex} gives the explicit
survival fraction $[1-G_s(R)]_+^d$. These formulas are compatible with the higher dimensional framework in
\cite{DengDuality2026}. Computational cost grows through rotational integration
and the representation of intersection volumes.

Possible applications include mobile boundary detection with uncertain
orientation, inspection with a spatial prior, and search designs that balance
typical travel against a completion guarantee. For such uses one may impose a
deadline $T\leq T_{\max}$ while minimizing $J$, or examine a weighted objective
$J+\lambda T$. Conley and Georgiou study this kind of mean--worst-case trade-off
for disk inspection~\cite{ConleyGeorgiou2025}. Nonuniform priors can also be
introduced by replacing equal scenario weights with the corresponding
probabilities. 

The present contribution is a general formulation and solution, implementations across
distinct geometries, and evaluated feasible numerical paths.
For the general strip, paired-line and triangle families, rigorous lower bounds
matching the best candidates are still absent. Further work should combine
geometric structure, order optimization, and validated numerical bounds to
determine and prove globally optimal.

%% file: sections/conclusion.tex
We have developed general formulation and solution to shortest expected path of Bellman's lost-in-a-forest problem as optimization of a
first arrival functional under the same boundary intersection constraints as
the minimax problem. The finite formulation replaces each unit segment weight
by the probability mass whose assigned first contact is still ahead. The survival representation gives a second, geometric
description of the objective. In a convex forest, it integrates the remaining
volume of admissible starting positions for the successive path prefixes.

This viewpoint yields particularly efficient formulas for the strip and
triangles. Starting position integration and integration along every straight
segment are analytic, leaving orientation and path geometry to numerical
approximation. The finite horizon convergence theorem explains the relation
between the weighted scenario problems and their continuum limit under
explicit regularity assumptions. The certification framework also identifies
which additional lower bounds and validated enclosures would be needed to
prove a numerical optimality gap.

The configurations and results demonstrate the general method. The line calculation agrees with the published average disk inspection value. Further work should establish and prove strict global optimality for individual forest shape
and identify transitions between path geometries.